\documentclass[11pt,a4paper]{amsart}
\usepackage[T1]{fontenc}
\usepackage{lmodern}
\usepackage{amsmath,amssymb,mathtools}
\usepackage[margin=27mm]{geometry}
\usepackage{microtype}
\usepackage{enumitem}
\usepackage[dvipsnames]{xcolor}
\definecolor{mydarksky}{RGB}{26,71,120}
\usepackage[colorlinks,
linkcolor=mydarksky,
anchorcolor=cyan,
citecolor=WildStrawberry
]{hyperref}
\newtheorem{maintheorem}{Theorem}

\newtheorem{theorem}{Theorem}[section]
\newtheorem{lemma}[theorem]{Lemma}
\newtheorem{proposition}[theorem]{Proposition}
\newtheorem{corollary}[theorem]{Corollary}
\theoremstyle{definition}
\newtheorem{definition}[theorem]{Definition}
\theoremstyle{remark}
\newtheorem{remark}[theorem]{Remark}
\numberwithin{equation}{section}
\setlist[enumerate]{label=(\roman*),leftmargin=2em,itemsep=0.15em,topsep=0.3em}
\allowdisplaybreaks[1]
\title[Generalized Electrical Lie algebras]{Generalized Electrical Lie Algebras and Model Wonderful Varieties}
\author{Zhenyu Zhou}
\address{Shenzhen International Center for Mathematics, Southern University of Science and Technology, Shenzhen, Guangdong, P. R. China}
\email{zhouzhenyu14@mails.ucas.ac.cn}
\begin{document}
\begin{abstract}
For each finite-dimensional complex simple Lie algebra $\mathfrak g$, we realize the generalized electrical Lie algebras of edge type with arbitrary edge parameters as Lie subalgebras of $\mathfrak g$.
In simply laced types, we classify ordered triangular tuples whose entries in the minimal nilpotent orbit and commute at nonadjacent vertices. The variety of such tuples is explicitly isomorphic to the product of the negative maximal unipotent group and the affine space of edge parameters.
For every simply connected algebraic group $G$ whose Lie algebra is $\mathfrak g$, the conjugates of electrical Lie subalgebras constructed in this paper under $G$ form a closed subvariety of the Grassmannian $\operatorname{Gr}_N(\mathfrak g)$. This subvariety is isomorphic as a $G$-variety to the model wonderful variety of $G$. We describe its the boundary divisors and $G$-orbits.
In every finite-dimensional irreducible $\mathfrak g$-module, the subspace of vectors annihilated by one of these subalgebra is one-dimensional.
\end{abstract}

\maketitle

\tableofcontents

\section{Introduction}

Electrical Lie algebras arose from Lam and Pylyavskyy's study \cite{LP2015} of planar electrical networks. 
They interpreted the operations of adjoining a boundary spike and of adjoining a boundary edge as one-parameter subgroups of a Lie group action. The star triangle transformation then leads to an ``electrical Serre relation'' in the corresponding Lie algebra. For a compactification of the network space, see also \cite{L2018}. 
The star triangle move yields $[e_i,[e_i,e_j]]=-2e_i$ for adjacent generators in type $A_{2n}$. In this type, they identify the real electrical Lie algebra with $\mathfrak {sp}_{2n}(\mathbb R)$. Its complexification therefore has dimension $n(2n+1)$, the number of positive roots of type $A_{2n}$. 
Su \cite{Su2014} studied the electrical Lie algebras of classical types and proved in each case that the dimension coincides with the number of positive roots, as conjectured in \cite[Conjecture 5.2]{LP2015}. Gao, Cai and Jiang \cite{GCJ2021} studied the electrical Lie algebra of type $D_4$ and classified all irreducible highest weight modules. Cai and Yan \cite{CY2022} identified the electrical Lie algebra of type $F_4$ with the Schrödinger algebra in $(5+1)$-dimensional spacetime. They also classified simple highest-weight modules and simple Whittaker modules for the Schrödinger algebra in $(n+1)$-dimensional spacetime. For the doubly infinite type $A$ chain, Nehme and Stroppel \cite{NS2025} introduced quantum electrical algebras and embed them as right coideal subalgebras of their quantum electric Hopf algebra.

Recently, Berenstein, Gainutdinov and Gorbounov \cite{BGG2025} introduced two types (vertex and edge) of generalized electrical Lie algebras for each Kac-Moody algebra $\mathfrak g$. 
In the vertex type, every vertex $i$ of the Dynkin diagram is assigned a parameter $a_i$ and the associated generator is $e_i+a_ih_i-a_i^2f_i$. The electrical Lie algebra of the vertex type is always a Lie subalgebra of $\mathfrak g$. The electrical Lie algebra of edge type is defined by generators and relations, with a parameter for each edge of the Dynkin, see below for details. Every electrical Lie algebra of vertex type  admits such a presentation for suitable edge parameters. In \cite[Problem 6]{BGG2025}, the authors ask for which parameters the edge type electrical Lie algebra can be embedded into $\mathfrak g$.

There is another motivation to investigate edge parameters. A nonzero element $x$ of a Lie algebra $\mathfrak g$ is extremal if $[x,[x,\mathfrak g]]\subseteq\mathbb Cx$. For a simply laced Dynkin diagram of finite type and of rank at least two, Draisma and in 't panhuis \cite{Di2008} showed that the extremal presentations of maximal dimension whose nonadjacent generators commute with each other are parametrized by the affine space of edge parameters. In rank one the single generator spans an abelian Lie algebra, so the only extremal functional in a presentation of maximal dimension is zero and the parameter space is a single point. We ask how the subalgebra arising from the electrical presentation vary up to conjugation and how their invariant vectors vary with the parameters. We relate these question by realizing Luna's model wonderful variety \cite{Luna2007} as the closure of a conjugacy orbit in a Grassmannian.

\subsection{Setting}
\label{Sec1.1}
Throughout, $\mathbb{C},\mathbb{R},\mathbb{Z}$, $\mathbb{N}$ denote the complex number field, the real number field, the ring of integers, the set of nonnegative integers, respectively. We write $\delta_{i,j}$ for the Kronecker delta.
Empty sums and products are understood to be $0$ and $1$, respectively.
For a variety $\mathcal V$, we write $\mathcal O_{\mathcal V}$ for its structure sheaf, $\mathbb C[\mathcal V]=\Gamma (\mathcal V,\mathcal O_{\mathcal V})$ for its ring of global sections, and $\mathcal O_{\mathcal V,v}$ for the local ring at $v\in\mathcal V$.

In this paper we will work over the base field $\mathbb C$. 
Let $G$ be the simply connected algebraic group with simple Lie
algebra $\mathfrak g$. Fix a maximal torus $T$ with Lie algebra
$\mathfrak h$, and fix Borel subgroups $B^{\pm}$ containing $T$. Denote the unipotent subgroups by $U^\pm$, and the root system by $\Phi=\Phi^+\sqcup\Phi^-$. Put $N=|\Phi^+|$.
Write $\mathfrak b^\pm=\operatorname{Lie}(B^\pm)$ and
$\mathfrak n^\pm=\operatorname{Lie}(U^\pm)$ for the corresponding Lie algebras. Then $\mathfrak b^\pm=\mathfrak h\oplus\mathfrak n^\pm$. Recall the decomposition of the root spaces $\mathfrak n^\pm=\bigoplus_{\alpha\in\Phi^+}\mathfrak g_{\pm\alpha}$.
For any root $\alpha\in\Phi$, we use the same symbol for the character of $T$ on the root space $\mathfrak g_{\alpha}$, that is, $\operatorname{Ad}(t)x=\alpha(t)x$ for any $t\in T$ and $x\in\mathfrak g_{\alpha}$.

Let $I$ and $E$ be the sets of vertices and edges of the Dynkin diagram. If two vertices $i,j\in I$ are connected by an edge in $E$, we write $i\sim j$ and denote that edge by $\overline{ij}$. In this case, we say $i$, $j$ are adjacent, and $i$ is a neighbor of $j$, and vice versa. We index each edge by the unordered pair of its vertices, and adopt the convention $\overline{ij}=\overline{ji}$. If two vertices $i,j\in I$ are not adjacent, we write $i\not\sim j$.

Denote the simple roots by $\Pi=\{\alpha_i\mid i\in I\}$. The Chevalley generators are $e_i,f_i,h_i$ $(i\in I)$, with conventions
\begin{align}\label{eq:1.1}
	[e_i,f_j]=\delta_{ij}h_i,
	\qquad [h_i,e_j]=a_{ij}e_j,
	\qquad [h_i,f_j]=-a_{ij}f_j,
\end{align}
where $a_{ij}=\alpha_j(h_i)$ and the Cartan matrix is $A=(a_{ij})$.
Suppose that the parameters $\mathbf b=(b_{ij})_{i,j\in I}$ satisfy 
\begin{align}\label{eq:conb}
	\text{$b_{ij}\in\mathbb C$, $b_{ij}=b_{ji}$ if $\overline{ij}\in E$ and $b_{ij}=0$ otherwise.}
\end{align}
The \emph {electrical Lie algebra of edge type} $\mathcal L_{\mathbb C}(A;\mathbf b)$ associated to $\mathfrak g$ is a Lie algebra generated by $x_i$ ($i\in I$) subject to the relations
\begin{align}\label{eq:pre}
	(\operatorname{ad}x_i)^{1-a_{ij}}x_j
	=-2\delta_{a_{ij},-1}\,b_{ij}x_i \qquad(i\ne j).
\end{align}
At $\mathbf b=\mathbf0$
one recovers the usual Serre relations and $\mathcal L_{\mathbb C}(A;\mathbf 0)\cong\mathfrak n^+$.

\subsection{Main theorems}

Our first result is a family of polynomial maps $X_i$, one for each $i\in I$. We use edge parameters $\mathbf d=(d_{ij})_{\overline{ij}\in E}\in\mathbb C^E$ in our construction. We also denote the edge parameter space by $\mathbb A^{E}$ when referring to the affine space. Note that $d_{ij}$ and $d_{ji}$ denote the same entry. For each edge parameter $\mathbf d$, the elements $X_i(\mathbf d)$'s generate a electrical Lie subalgebra of $\mathfrak g$. This is achieved by choosing a bipartition of the vertices of the Dynkin diagram and defining generators with respect to this bipartition for simply laced types. The realization for non-simply laced types then follows by the method of folding the Dynkin diagram. The parameters in (\ref{eq:pre}) are $b_{ij}=a_{ij}a_{ji}d_{ij}$ for $\overline{ij}\in E$, and $b_{ij}=0$ if $i\not\sim j$. Explicitly, $b_{ij}=d_{ij},\;2d_{ij},\;3d_{ij}$ on the edge $\overline{ij}$ has multiplicities $1$, $2$ or $3$ respectively. We write it as $\mathbf b(\mathbf d)$.
\begin{maintheorem}[Theorem \ref{thm:2.5} and Theorem \ref{thm:3.6}]\label{thm:A}
	For every finite-dimensional simple Lie algebra $\mathfrak g$, there exist polynomial maps
	$X_i:\mathbb C^E\to e_i+\mathfrak n^-$ ($i\in I$) such that
	the assignment $x_i\mapsto X_i(\mathbf d)$ embeds
	$\mathcal L_{\mathbb C}(A;\mathbf b(\mathbf d))$ into $\mathfrak g$ for $\mathbf d\in\mathbb C^{E}$.
\end{maintheorem}
This theorem shows that the electrical Lie algebra of edge type can be embedded into $\mathfrak g$ for all parameters $\mathbf b$ satisfying (\ref{eq:conb}) when $\mathfrak g$ is of finite type.  The following Theorems \ref{thm:B}-\ref{thm:D} are all based on the construction in Theorem \ref{thm:A}.

In the simply laced type the simple positive root vectors $e_i$ ($i\in I$) all belong to the minimal nonzero nilpotent orbit $\mathbb O_{\min}$. Let $\mathcal T$ be the reduced variety of ordered tuples $(y_i)_{i\in I}$ with $y_i\in(e_i+\mathfrak b^-)\cap\mathbb O_{\min}$ and $[y_i,y_j]=0$ for $i\not\sim j$. We have proved that for every $(y_i)_{i\in I}\in\mathcal T$, there is a unique pair $(u,\mathbb d)\in U^{-}\times\mathbb A^{E}$ such that $y_i=\operatorname{Ad}X_i(\mathbf d)$ for every $i\in I$. In detail, we have
\begin{maintheorem}[Theorem \ref{thm:3.2}]\label{thm:B}
	In the case of $\mathfrak g$ being simply laced, the morphism
	\begin{align}
		\Psi:U^-\times\mathbb A^E\longrightarrow\mathcal T\quad\text{by}\;\;
		(u,\mathbf d)\longmapsto
		\bigl(\operatorname{Ad}(u)X_i(\mathbf d)\bigr)_{i\in I}
	\end{align}
	is an isomorphism of affine varieties. Let $\kappa$ be the invariant
	bilinear form on $\mathfrak g$ with $\kappa(e_i,f_i)=1$. The inverse image $\Psi^{-1}((y_i)_{i\in I})$ has coordinates $d_{ij}=\kappa(y_i,y_j)$ ($\overline{ij}\in E$) in the second factor $\mathbb A^{E}$.
\end{maintheorem}

We now return to all finite types. Denote by $\mathfrak l_{\mathbf d}$ the Lie subalgebra of $\mathfrak g$ generated by $X_{i}(\mathbf d)$ ($i\in I$), that is, the image of the embedding $\mathcal L_{\mathbb C}(A;\mathbf b(\mathbf d))\hookrightarrow\mathfrak g$ by $x_i\mapsto X_i(\mathbf d)$ in the construction of Theorem \ref{thm:A}. Then $\dim \mathfrak l_{\mathbf d}=N$ and
$\mathfrak g=\mathfrak b^-\oplus\mathfrak l_{\mathbf d}$ as vector
spaces. So the conjugates of $\mathfrak l_{\mathbf d}$ under $G$ can be studied in the Grassmannian of $\mathfrak g$. In every finite type we identify the union of all orbits $\bigcup_{\mathbf d\in\mathbb A^{E}}G\cdot\mathfrak l_{\mathbf d}$ with Luna's model wonderful variety $\mathcal M_{G}$ \cite{Luna2007} of $G$. Set
$S(\mathbf d)=\{\overline{ij}\in E\mid d_{ij}\ne0\}$. 
\begin{maintheorem}[Theorem \ref{thm:wonderfulX}, Theorem \ref{thm:Xdivorb}, Theorem \ref{thm:wonderY} and Proposition \ref{prop:affiso}]\label{thm:C}
	Write $\mathbf 1=(1)_{\overline{ij}\in E}\in\mathbb A^{E}$.
	The closed subvariety
	\begin{align}
		\mathcal Y=\overline{G\cdot\mathfrak l_{\mathbf1}}
		=\bigcup_{\mathbf d\in\mathbb A^E}G\cdot\mathfrak l_{\mathbf d}
		\ \subseteq\operatorname{Gr}_N(\mathfrak g)
	\end{align}
	is $G$-equivariantly isomorphic to the model wonderful variety
	$\mathcal M_G$. 
	
	Let $Q:\mathbb A^{E}\longrightarrow \mathcal Y$ be the morphism $\mathbf d\mapsto\mathfrak l_{\mathbf d}$. The pullback of every boundary divisor of $\mathcal Y$ to $\mathbb A^{E}$ under $Q$ is a reduced divisor determined by $d_{iw}=0$ ($\overline{iw}\in E$).
	
	The orbits $G\cdot\mathfrak l_{\mathbf d}$ and $G\cdot\mathfrak l_{\mathbf d'}$ coincide if and only if $S(\mathbf d)=S(\mathbf d')$, thus $S(\mathbf d)$ is well defined as the support of the orbit $G\cdot\mathfrak l_{\mathbf d}$ in $E$. 
	The orbit $G\cdot\mathfrak l_{\mathbf d}$ has dimension
	$N+|S(\mathbf d)|$, and its closure in $\mathcal Y$ is the union of the orbits with supports contained in $S(\mathbf d)$.
	
	Set $\mathcal Y^\circ=\{\mathfrak l\in\mathcal Y\mid \mathfrak g=\mathfrak l\oplus\mathfrak{b}^{-}\}$, there exists an isomorphism $U^-\times\mathbb A^E\overset{\sim}{\longrightarrow}\mathcal Y^\circ$ of affine varieties given by $(u,\mathbf d)\longmapsto\operatorname{Ad}(u)\mathfrak l_{\mathbf d}$.
\end{maintheorem}
The spherical roots of $\mathcal Y$ are $\{\alpha_i+\alpha_j\mid \overline{ij}\in E\}$.  The unique closed orbit is $G\cdot\mathfrak n^+\simeq G/B^+$. The $G$-orbits in $\mathcal Y$ parametrize the $G$-equivariant isomorphism classes of model homogeneous spaces, the quasi-affine homogeneous spaces is model if its ring of regular functions, viewed as a $G$-module under left translation, is isomorphic to the direct sum of all finite-dimensional irreducible $G$-modules with multiplicity one. 

As a consequence of identifying $\mathcal Y$ with the model wonderful variety $\mathcal M_{G}$, we deduce that the space of invariant vectors of $\mathfrak l_{\mathbf d}$ in every finite-dimensional irreducible $\mathfrak g$-module $V(\lambda)$ has dimension one. Fix a nonzero highest weight vector $v_{\lambda}^{+}\in A(\lambda)$. Denote by $V(\lambda)^{\mathfrak l_{\mathbf d}}$ the subspace of $V(\lambda)$ consisting of vectors annihilated by $\mathfrak l_{\mathbf d}$. At $\mathbf d=\mathbf 0$, the subspace is $V(\lambda)^{\mathfrak n^+}=\mathbb Cv_{\lambda}^+$. The next theorem describes how the invariant vector normalized by its component of highest weight varies with $\mathbf d$.
\begin{maintheorem}[Theorem \ref{thm:onedim} and Theorem \ref{thm:poly}]\label{thm:D}
	For every dominant integral weight $\lambda$ and every edge parameter
	$\mathbf d\in\mathbb A^E$, one has
	$\dim V(\lambda)^{\mathfrak l_{\mathbf d}}=1$. Moreover,
	there exists a unique element $p_\lambda(\mathbf d)\in V(\lambda)^{\mathfrak l_{\mathbf d}}$ with highest weight component
	$v_\lambda^+$. In addition, $p_\lambda(\mathbf d)$ depends polynomially on $\mathbf d$, and its weight
	components satisfy
	\begin{align}
		(p_\lambda(\mathbf d))_\mu=
		\begin{cases}
			\prod\limits_{\overline{ij}\in E}d_{ij}^{m_{ij}}
			(p_\lambda(\mathbf1))_\mu,
			&\text{if }\lambda-\mu=\sum\limits_{\overline{ij}\in E}m_{ij}(\alpha_i+\alpha_j)\text{ with }
			(m_{ij})\in\mathbb N^E,\\
			0,  &\text{if no such expression exists.}
		\end{cases}
	\end{align}
	The exponents in the first case are unique.
\end{maintheorem}

This paper is organized as follows.
Section~\ref{sec2} treats the electrical presentations and constructs polynomial electrical generators for simply laced types. In Section \ref{sec3} classify the ordered triangular tuples in $\mathcal T$  under conjugation of $U^-$ for simply laced types. Moreover, we use diagram folding to construct realizations for non-simply laced types in this section. Section \ref{sec4} identifies the union of the $G$-orbits of the subalgebra $\mathfrak l_{\mathbf d}$ as a $G$-variety with the model wonderful variety, and describes its boundary divisors and orbits. Section \ref{sec5} proves that $V(\lambda)^{\mathfrak l_{\mathbf d}}$ is one-dimensional and describes the polynomial dependence of its normalized generator on the edge parameters.

\section{Electrical Lie algebras of edge type}
\label{sec2}

\subsection{Electrical deformation of the Serre relations}

In this section, let $R$ be a commutative unital $\mathbb C$-algebra and put $\mathfrak g_R=R\otimes\mathfrak g$. We use the notation of Section \ref{Sec1.1}. Take $\mathbf b=(b_{ij})_{i,j\in I}$ to satisfy (\ref{eq:conb}) with $\mathbb C$ being replaced by $R$.

\begin{definition}\label{def:presentation}
The \emph{electrical presentation} $\mathcal L_R(A;\mathbf b)$ is the
$R$-Lie algebra with generators $\{x_i\mid i\in I\}$, and the generalized Serre relations
\begin{equation}\label{eq:relations}
 (\operatorname{ad}x_i)^{1-a_{ij}}x_j
   =-2\delta_{a_{ij},-1}b_{ij}x_i
 \qquad(i\ne j).
\end{equation}
A \emph{realization} of this presentation in $\mathfrak g_R$ is an injective $R$-Lie algebra homomorphism to $\mathfrak g_R$. 
\end{definition}

\begin{definition}
	Let $\{z_i\mid i\in I\}$ be a set of formal variables and
	let $\mathfrak F_R$ be the free $R$-Lie algebra generated by $\{z_i\mid i\in I\}$. A \emph{Lie monomial} in $\{z_i\mid i\in I\}$ is defined recursively by the following rules: each $z_i$ is a Lie monomial; if $u$ and $v$ are two Lie monomials, then $[u,v]$ is a Lie monomial; there are no other Lie monomials. A \emph{Lie polynomial} over $R$ in the variables $\{z_i\mid i\in I\}$ is an element of $\mathfrak F_R$. Set
	\begin{align}
		\mathfrak F_R[0]=0,\quad
		\mathfrak F_R[1]=\bigoplus_{i\in I}Rz_i,
	\end{align}
	and define
	\begin{align}
		\mathfrak F_R[k]=\sum_{p,q>0,\atop p+q=k}[\mathfrak F_R[p],\mathfrak F_R[q]]
	\end{align}
	recursively for $k>1$. By definition, $\mathfrak F_R=\bigoplus_{k\in\mathbb{N}}\mathfrak F_R[k]$ is a graded $R$-module. A nonzero element $v\in\mathfrak F_R$ is called \emph{homogeneous of degree $k$} if $v\in\mathfrak F_R[k]$. For convenience, the zero element is regarded as homogeneous of every degree. Given a Lie polynomial $P$, for any $R$-Lie algebra $\mathfrak r$ and any tuple $(a_i)_{i\in I}$ in $\mathfrak r$, the \emph{evaluation} $P(a_i\mid i\in I)$ of $P$ at $(a_i)_{i\in I}$ is defined by $z_i\mapsto a_i$.
\end{definition}
Since $\mathcal L_R(A;\mathbf b)$ is generated by $\{x_i\mid\ i\in I\}$, there exists a canonical quotient homomorphism $\mathfrak F_R\longrightarrow \mathcal L_R(A;\mathbf b)$ given by $z_i\longmapsto x_i$. We can define a filtration $F_{\bullet}$ on $\mathcal L_R(A;\mathbf b)$ as follows. Let $F_m\mathcal L_R(A;\mathbf b)=0$ for $m\leqslant 0$, and define $F_m\mathcal L_R(A;\mathbf b)$ to be the image of $\bigoplus_{k=1}^m\mathfrak F_R[k]$ under the quotient map for $m\geqslant1$. Equivalently, $F_m\mathcal L_R(A;\mathbf b)$ is the $R$-submodule spanned by the evaluation at  $(x_i)_{i\in I}$ of all Lie monomials of degree at most $m$. Thus $F_\bullet$ is increasing
\begin{align}
	0=F_0\mathcal L_R(A;\mathbf b)\subseteq F_1\mathcal L_R(A;\mathbf b)\subseteq F_2\mathcal L_R(A;\mathbf b)\subseteq \cdots,
\end{align}
and exhaustive
\begin{align}\label{eq:exFm}
	\bigcup_{m\in\mathbb{N}}F_m\mathcal L_R(A;\mathbf b)=\mathcal L_R(A;\mathbf b).
\end{align}
Moreover, it is compatible with the Lie bracket, so
\begin{align}
	[F_p\mathcal L_R(A;\mathbf b),F_q\mathcal L_R(A;\mathbf b)]\subseteq F_{p+q}\mathcal L_R(A;\mathbf b)
\end{align}
The associated graded $R$-Lie algebra is 
\begin{align}
	\operatorname{gr}_F\mathcal L_R(A;\mathbf b)=\bigoplus_{m\in\mathbb N}F_m\mathcal L_R(A;\mathbf b)/F_{m-1}\mathcal L_R(A;\mathbf b).
\end{align}

On the other hand, we have a grading on $\mathfrak g_{R}$ with respect to the root height as follows. Fix simple roots $\{\alpha_i\mid i\in I\}$ and define the height of a root $\alpha=\sum_{i\in I}n_i\alpha_i$ by $\operatorname{ht}(\alpha)=\sum_{i\in I}n_i$. Here $\alpha$ may be positive or negative. In particular, $\operatorname{ht}(-\alpha)=-\operatorname{ht}(\alpha)$. The \emph{root-height grading} on $\mathfrak g_R$ is defined by $\mathfrak g_R[0]=R\otimes_{\mathbb C}\mathfrak{h}$ and
\begin{align}
	\mathfrak g_R[k]=\bigoplus_{\alpha\in\Phi,\;\operatorname{ht}(\alpha)=k}(R\otimes_{\mathbb C}\mathfrak g_\alpha)\qquad (k\in\mathbb{Z}\setminus\{0\}).
\end{align}
Thus
\begin{align}\label{eq:dirsum}
	\mathfrak g_R=\bigoplus_{k\in\mathbb Z}\mathfrak g_R[k],\qquad [\mathfrak g_R[p],\mathfrak g_R[q]]\subseteq\mathfrak g_R[p+q].
\end{align}
The \emph{height filtration} $F_{\bullet}$ associated with this grading is
\begin{align}
	F_m\mathfrak g_R=\bigoplus_{k\leqslant m}\mathfrak g_R[k]\qquad (m\in\mathbb Z).
\end{align}
It is easy to see
\begin{align}
	\cdots\subseteq F_m\mathfrak g_R\subseteq F_{m+1}\mathfrak g_R\subseteq\cdots,\quad \bigcup_{m\in\mathbb Z}F_m\mathfrak g_R=\mathfrak g_R, \quad\text{and}\quad [F_p\mathfrak g_R,F_q\mathfrak g_R]\subseteq F_{p+q}\mathfrak g_R.
\end{align}
In particular,
\begin{align}
	F_{-1}\mathfrak g_R=R\otimes_{\mathbb C}\mathfrak n^{-}\quad\text{and}\quad F_{0}\mathfrak g_R=R\otimes_{\mathbb C}\mathfrak b^{-}.
\end{align}
The associated graded $R$-Lie algebra is 
\begin{align}
	\operatorname{gr}_F\mathfrak g_R=\bigoplus_{m\in\mathbb Z}F_m\mathfrak g_R/F_{m-1}\mathfrak g_R.
\end{align}

\begin{lemma}
	\label{lem:2.3}
	Let $(X_i)_{i\in I}$ be a tuple with $X_i\in e_i+R\otimes\mathfrak b^-$ satisfying \eqref{eq:relations}. The following holds.
	\begin{enumerate}
		\item The homomorphism $\varphi:\mathcal L_R(A;\mathbf b)\longrightarrow \mathfrak g_R$ given by $x_i\mapsto X_i$($i\in I$) is injective, and the filtration $F_{\bullet}$ on the presentation satisfies
		\begin{align}
			\operatorname{gr}_F\mathcal L_R(A;\mathbf b)
			\simeq R\otimes\mathfrak n^+.
		\end{align}
		\item Choose homogeneous Lie polynomials $P_1,\cdots,P_N$ over $\mathbb C$ whose evaluations at $(e_i)_{i\in I}$
		form a basis of $\mathfrak n^+$.  Then their evaluations at 
		$(x_i)_{i\in I}$ and  at $(X_i)_{i\in I}$ are $R$-bases of $\mathcal L_R(A;\mathbf b)$ and its image $\varphi(\mathcal L_R(A;\mathbf b))$, respectively.
		\item The projection $pr_2$ to the second factor of the decomposition $\mathfrak g_R=(R\otimes\mathfrak b^-)\oplus (R\otimes \mathfrak n^+)$ induces an isomorphism of $R$-modules
		\begin{align}\label{eq:isophin}
			\varphi(\mathcal L_R(A;\mathbf b))\xlongrightarrow{\sim} R\otimes\mathfrak n^+.
		\end{align}
		Consequently, $\mathfrak g_{R}=(R\otimes\mathfrak b^-)\oplus\varphi(\mathcal L_R(A;\mathbf b))$ as $R$-modules.
	\end{enumerate}
\end{lemma}

\begin{proof}
Let $\overline{x}_i$ be the image of $x_i$ in the quotient $F_1\mathcal L_R(A;\mathbf b)/F_0\mathcal L_R(A;\mathbf b)$. These $\overline{x}_i$'s generate $\operatorname{gr}_F\mathcal L_R(A;\mathbf b)$ and satisfy the Serre relation by \eqref{eq:relations}. Hence there exists a surjective homomorphism $\iota:R\otimes\mathfrak n^+\longrightarrow\operatorname{gr}_F\mathcal L_R(A;\mathbf b)$ of $R$-Lie algebras by sending $e_i$ to $\overline{x}_i$.

However, (\ref{eq:dirsum}) implies that $\operatorname{gr}_F\mathfrak g_R\cong \mathfrak g_R$.
The images of $X_i$ and $e_i$ in $\operatorname{gr}_F\mathfrak g_R$ coincide since $X_i-e_i\in R\otimes \mathfrak b^{-}$, thus the map $\varphi$ preserves the filtration, that is, $\varphi(F_m\mathcal L_R(A;\mathbf b))\subseteq F_m\mathfrak g_R$ for all $m\in\mathbb Z$, and it induces a graded homomorphism $\operatorname{gr}\varphi:\operatorname{gr}_F\mathcal L_R(A;\mathbf b)\longrightarrow \operatorname{gr}_F\mathfrak g_R$ with $\operatorname{gr}\varphi (\overline{x}_i)=\overline{X}_i=\overline{e}_i$. The composition $\operatorname{gr}\varphi\circ \iota$ gives the natural inclusion $R\otimes\mathfrak n^+\lhook\joinrel\longrightarrow\operatorname{gr}_F\mathfrak g_R\cong\mathfrak g_R$ by sending the generator $e_i$ to $\overline{e}_i$. Therefore, $\iota$ is an isomorphism and $\operatorname{gr}\varphi$ is injective. Since $F_0\mathcal L_R(A;\mathbf b)=0$, the image of a nonzero element in the kernel of $\varphi$ in $\operatorname{gr}_F\mathcal L_R(A;\mathbf b)$ would be nonzero, hence $\varphi$ is also injective.

Suppose that the Lie polynomial $P_k$ has degree $m_k$, we use the same symbols $P_k$ for the extension to $\mathfrak F_R[m_k]$ ($k=1,\cdots, N$). Their evaluations at $(\overline{x}_i)_{i\in I}$ form an $R$-basis of $\operatorname{gr}_F\mathcal L_R(A;\mathbf b)$
since $P_k(\overline{x}_i\mid i\in I)=P_k(\iota(e_i)\mid i\in I)=\iota(P_k(e_i\mid i\in I))$ and $\iota$ is an isomorphism. In particular, $\{P_k(\overline{x_i}\mid i\in I)\mid m_k=m\}$ is an $R$-basis of $F_m\mathcal L_R(A;\mathbf b)/F_{m-1}\mathcal L_R(A;\mathbf b)$. Induction on $m$ shows
\begin{align}\label{eq:spanFm}
	F_m\mathcal L_R(A;\mathbf b)=\sum_{m_k\leqslant m} RP_k(x_i\mid i\in I).
\end{align}
The above equation together with (\ref{eq:exFm}) proves that $\mathcal L_R(A;\mathbf b)$ is spanned by $\{P_k(x_i\mid i\in I)\mid k=1,\cdots,N\}$ over $R$. 
Suppose there exists an $R$-linear relation
\begin{align}
	\sum_{k=1}^Nc_kP_k(x_i\mid i\in I)=0
\end{align}
with some coefficients $c_k$  nonzero. Let $m'=\max\{m_k\mid c_k\neq 0\}$, then the $R$-linear relation in the quotient $F_{m'}\mathcal L_R(A;\mathbf b)/F_{m'-1}\mathcal L_R(A;\mathbf b)$ is
\begin{align}
	\sum_{m_k=m'}c_kP_k(\overline{x}_i\mid i\in I)=0,
\end{align}
this yields a contradiction because all $P_k(\overline{x}_i\mid i\in I)$ with $m_k=m'$ form an $R$-basis of this graded piece. Therefore,
\begin{align}
	\mathcal L_R(A;\mathbf b)=\bigoplus_{k=1}^N RP_k(x_i\mid i\in I).
\end{align}
The injective homomorphism $\varphi$ then gives
\begin{align}\label{eq:basisphi}
	\varphi(\mathcal L_R(A;\mathbf b))=\bigoplus_{k=1}^N RP_k(X_i\mid i\in I).
\end{align}

On the other hand, $P_k(X_i\mid i\in I)-P_k(e_i\mid i\in I)\in F_{m_k-1}\mathfrak g_R$. The projection $pr_2$ annihilates $F_0\mathfrak g_R$, hence
\begin{align}\label{eq:2.21}
	pr_2 (P_k(X_i\mid i\in I))=P_k(e_i\mid i\in I)+\sum_{m_l<m_k}a_{kl}P_l(e_i\mid i\in I)\qquad (a_{kl}\in R).
\end{align}
Rearrange $P_k$'s such that $m_1\leqslant \cdots\leqslant m_N$. By (\ref{eq:2.21}), the matrix of $pr_2$ on $\varphi(\mathcal L_R(A;\mathbf b))$ in the constructed bases is unitriangular, and hence is invertible over $R$. This proves the isomorphism (\ref{eq:isophin}).
\end{proof}

We recall the vertex construction of
Berenstein--Gainutdinov--Gorbounov
\cite[Theorems 1.2--1.3]{BGG2025}, including a proof of the relations
to specify the normalization at a multiple edge.

\begin{proposition}\label{prop:vertex}
For $\mathbf a=(a_i)_{i\in I}\in R^I$, put
\begin{equation}\label{eq:verui}
 u_i(\mathbf a)=e_i+a_i h_i-a_i^2f_i
       =\exp(-a_i\operatorname{ad}f_i)e_i.
\end{equation}
These elements satisfy \eqref{eq:relations} with $b_{ij}=a_{ji}a_ia_j$ whenever $a_{ij}=-1$.
They consequently realize this presentation over $R$.
\end{proposition}

\begin{proof}
Fix $i\ne j$. Consider the adjoint action of the
$\mathfrak{sl}_2$-triple $(e_i,f_i,h_i)$. The root string through $e_j$ span an irreducible $\mathfrak{sl}_2$-module of dimension $1-a_{ij}$ with lowest weight vector $e_j$, and 
the root string through $f_j$ span an irreducible $\mathfrak{sl}_2$-module of dimension
$1-a_{ij}$ with highest weight vector $f_j$. Each of these two strings is annihilated by  $(\operatorname{ad}e_i)^{1-a_{ij}}$. Conjugation by $\exp(-a_i\operatorname{ad}f_i)$ gives that these two strings are also annihilated by $(\operatorname{ad}u_i(\mathbf a))^{1-a_{ij}}$. In particular,
\begin{align}\label{eq:adej}
	(\operatorname{ad}u_i(\mathbf a))^{1-a_{ij}}e_j=(\operatorname{ad}u_i(\mathbf a))^{1-a_{ij}}f_j=0.
\end{align}

It remains to apply $(\operatorname{ad}u_i(\mathbf a))^{1-a_{ij}}$ to $h_j$.  Directly, we have
\begin{align}\label{eq:2.24}
	[u_i(\mathbf a),h_j]=-a_{ji}(e_i+a_i^2f_i),
	\qquad
	[u_i(\mathbf a),e_i+a_i^2f_i]=2a_i u_i(\mathbf a).
\end{align}
Hence 
\begin{align}\label{eq:adh} 
	(\operatorname{ad}u_i(\mathbf a))^2h_j=-2a_{ji}a_i u_i(\mathbf a),\qquad(\operatorname{ad}u_i(\mathbf a))^3h_j=0.
\end{align}
If $a_{ij}=0$, then $a_{ji}=0$. so (\ref{eq:adej}) and (\ref{eq:2.24}) give $[u_i(\mathbf a),u_j(\mathbf a)]=0$.
If $a_{ij}=-1$, then (\ref{eq:adej}) and the first identity in (\ref{eq:adh}) gives
$(\operatorname{ad}u_i(\mathbf a))^2u_j(\mathbf a)=-2a_{ji}a_i a_j u_i(\mathbf a)$.
If $a_{ij}<-1$, then $1-a_{ij}\geqslant 3$, so $(\operatorname{ad}u_i(\mathbf a))^{1-a_{ij}}u_j(\mathbf a)=0$ by (\ref{eq:adej}) and the second identity in (\ref{eq:adh}). This proves all the generalized Serre relations (\ref{eq:relations}). The realization of this presentation thus obtained by the injective homomorphism $\varphi$ in Lemma~\ref{lem:2.3}.
\end{proof}

\subsection{Realization in simply laced types}

Assume for the moment that $\mathfrak g$ is simply laced. Equivalently, $\mathfrak g$ is of type $A_\ell$ ($\ell\geqslant 1$), $D_{\ell}$ ($\ell\geqslant 4$), $E_6$, $E_7$ or $E_8$. Normalize the invariant bilinear form so that every root has squared length $2$.
Choose a bipartition
\begin{align}
	I=B\sqcup W
\end{align}
of vertices of its Dynkin diagram such that 
\begin{align}
	&\text{the two vertices of every edge belong to different subsets,}\label{bipa1}\\
	&\text{and every vertex in $W$ has at most two neighbors.}\label{bipa2}
\end{align} 
Such a bipartition exists because the diagram is a tree. In types $D$ and $E$, put the unique vertex who has three neighborhoods in $B$. In type $A$, every vertex has neighborhoods at most two. For example, the bipartition of type $E_6$ is given by $B=\{1,4,6\}$ and $W=\{2,3,5\}$ as the following diagram shows.

\quad

\begin{center}
	\begin{picture}(20,40)
		\put(-200,0){$E_6$:}
		\put(-84,0){\circle*{6}}
		\put(-84,-14){\small$1$}
		\put(-81,0){\line(1,0){36}}
		\put(-42,0){\circle{6}}
		\put(-42,-14){\small$3$}
		\put(-39,0){\line(1,0){36}}
		\put(0,0){\circle*{6}}\put(0,-14){\small$4$}
		\put(0,3){\line(0,1){32}}
		\put(0,38){\circle{6}}
		\put(7,35){\small $2$}
		\put(3,0){\line(1,0){36}}
		\put(42,0){\circle{6}}
		\put(42,-14){\small$5$}
		\put(45,0){\line(1,0){36}}
		\put(84,0){\circle*{6}}
		\put(84,-14){\small$6$}
	\end{picture}	
\end{center}

\quad

\quad

For type $A_1$ take $B=I$ and $W=\emptyset$. 
We use parameters $\mathbf d=(d_e)_{e\in E}$, which in the simply
laced case are the electrical parameters $\mathbf b$ themselves.

\begin{theorem}\label{thm:2.5}
For arbitrary $\mathbf d=(d_e)_{e\in E}\in R^{E}$, define
\begin{equation}\label{eq:generators}
 \begin{aligned}
 X_i(\mathbf d)&=e_i &&(i\in B),\\
 X_w(\mathbf d)&=e_w+\sum_{i\sim w}d_{iw}f_i-\frac12[\sum_{i\sim w}d_{iw}f_i,[\sum_{i\sim w}d_{iw}f_i,f_w]] &&(w\in W).
 \end{aligned}
\end{equation}
The assignment $x_i\mapsto X_i(\mathbf d)$ defines an injective $R$-Lie algebra homomorphism $\mathcal L_R(A;\mathbf d)\longrightarrow\mathfrak g_R$. When $\mathbf d\in\mathbb C^{E}$, each $X_i(\mathbf d)$ is conjugate to $e_i$ under $U^{-}$.
\end{theorem}

\begin{proof}
For $w\in W$ and $i\in B$ such that $i\sim w$, we compute
\begin{equation}\label{eq:bracketsfff}
 [[f_i,f_w],e_w]=f_i,
 \quad [[f_i,f_w],e_i]=-f_w,
 \quad [[f_i,f_w],f_i]=[[f_i,f_w],f_w]=0.
\end{equation}
For distinct $i,j\in B$ such that $i\sim w$ and $j\sim w$, the sum $\alpha_i+\alpha_j+2\alpha_w$ can not be a root of $\mathfrak g$ since it has squared length $4$ while any root of $\mathfrak g$ must have squared length $2$, and the sum $\alpha_j-\alpha_i-\alpha_w$ is also not a root of $\mathfrak g$, hence we have
\begin{align}\label{eq:comrel}
	[[f_i,f_w],[f_j,f_w]]=0,\qquad [[f_i,f_w],e_j]=0.
\end{align}
Moreover, the Jacobi identity gives
\begin{align}\label{eq:jacobi}
	[[f_i,f_w],f_j]+[f_i,[f_j,f_w]]=[[f_i,f_j],f_w]=0.
\end{align}

Each $[f_i,f_w]\in\mathfrak n^-$, so its adjoint action
is nilpotent. By the first identity in (\ref{eq:comrel}) we may define the commuting product
\begin{equation}\label{eq:g_w}
 g_w=\prod_{i\sim w}\exp(d_{iw}[f_i,f_w])
        \in U^-(R),
\end{equation}
We claim that
\begin{align}\label{eq:conj}
	\operatorname{Ad}(g_w)e_w=X_w(\mathbf d)\quad\text{for any }w\in W.
\end{align}
If $w$ has no neighbor vertex, this identity is trivial. If $w$ has a unique neighbor vertex $i$, then Eq. (\ref{eq:generators}) and (\ref{eq:bracketsfff}) gives
\begin{align}
	\operatorname{Ad}(g_w)e_w=\exp(d_{iw}\operatorname{ad}[f_i,f_w])e_w=e_w+d_{iw}f_i=X_w(\mathbf d).
\end{align}
If $w$ has two neighbor vertices $i,j$, then (\ref{eq:bracketsfff}) gives
\begin{align}
	\operatorname{Ad}(g_w)e_w=e_w+d_{iw}f_i+d_{jw}f_j+d_{iw}d_{jw}[[f_j,f_w],f_i].
\end{align}
On the other hand, Eq. (\ref{eq:generators}), (\ref{eq:bracketsfff}) and (\ref{eq:jacobi}) imply
\begin{align}
	X_w(\mathbf d)=&\:e_w+d_{iw}f_i+d_{jw}f_j-\frac{1}{2}d_{iw}^2[f_i,[f_i,f_w]]-\frac{1}{2}d_{jw}^2[f_j,[f_j,f_w]]\nonumber\\
	&\:-\frac{1}{2}d_{jw}d_{iw}[f_i,[f_j,f_w]]-\frac{1}{2}d_{iw}d_{jw}[f_j,[f_i,f_w]]\nonumber\\
	=&\:e_w+d_{iw}f_i+d_{jw}f_j+d_{iw}d_{jw}[[f_j,f_w],f_i]=\operatorname{Ad}(g_w)e_w.
\end{align}
Thus (\ref{eq:conj}) holds in every case. Together with $X_i(\mathbf d)=e_i$ for $i\in B$, this prove the assertion on conjugacy of the theorem.

Next we verify the relation (\ref{eq:relations}) for the elements defined in (\ref{eq:generators}).
For an edge $\overline{iw}\in E$ with $i\in B$ and $w\in W$, Eqs (\ref{eq:bracketsfff}) and (\refeq{eq:comrel}) give
\[
 \operatorname{Ad}(g_w^{-1})X_i(\mathbf d)=\operatorname{Ad}(g_w^{-1})e_i=e_i+d_{iw}f_w.
\]
The subalgebra of $\mathfrak g$ with respect to the vertices $i$ and $w$ is of type $A_2$. We directly compute
\begin{align}
	[e_w,[e_w,e_i+d_{iw}f_w]]=-2d_{iw}e_w,
\end{align}
and 
\begin{align}
	[e_i+d_{iw}f_w,[e_i+d_{iw}f_w,e_w]]=-2d_{iw}(e_i+d_{iw}f_w).
\end{align}
Conjugating back by $\operatorname{Ad}(g_w)$ proves 
\begin{align}\label{eq:sere1}
	\operatorname{ad}(X_w(\mathbf d))^2X_i(\mathbf d)=-2d_{iw}X_w(\mathbf d)\quad\text{and}\quad \operatorname{ad}(X_i(\mathbf d))^2X_w(\mathbf d)=-2d_{iw}X_i(\mathbf d).
\end{align}
If $i\in B$ and $w\in W$ with $i\not\sim w$, then $e_i$ commutes with $e_w$ and with every $f_j$ ($j\neq i$). Eq. (\ref{eq:generators}) therefore gives
\begin{align}\label{eq:sere2}
	[X_i(\mathbf d),X_w(\mathbf d)]=0.
\end{align}
For two distinct vertices $i,j\in B$, 
\begin{align}\label{eq:sere3}
	[X_i(\mathbf d),X_j(\mathbf d)]=[e_i,e_j]=0.
\end{align}

It remains to prove that $X_w(\mathbf b)$ and $X_v(\mathbf b)$ commute  for distinct $w,v\in W$. Expanding (\ref{eq:generators}) gives
\begin{align}\label{eq:expanding}
	X_w(\mathbf d)=\begin{cases}
		e_w+d_{iw}f_i+d_{jw}f_j-d_{iw}d_{jw}[f_i,[f_j,f_w]], &\text{if $w$ has two neighbors $i,j$},\\
		e_w+d_{iw}f_i, &\text{if $w$ has a unique neighbor $i$}.
	\end{cases}
\end{align}
If $w$ has two neighbors $i$ and $j$, set
$q_w=[f_i,[f_j,f_w]]$. Otherwise, put $q_w=0$.
Every $\operatorname{ad}(f_k)$ annihilates $q_w$ for $k\in B$. Expending the exponential gives
\begin{align}
	\exp(t\sum_{k\in B}\operatorname{ad}(f_k))f_w=f_w+t\sum_{k\in B}[f_k,f_w]+t^2q_w.
\end{align}
Since $[f_w,f_v]=0$, comparison of the
coefficient of $t^4$ in
\begin{align}
	[\exp(t\sum_{k\in B}\operatorname{ad}(f_k))f_w,\exp(t\sum_{k\in B}\operatorname{ad}(f_k))f_v]=\exp(t\sum_{k\in B}\operatorname{ad}(f_k))[f_w,f_v]=0
\end{align}
gives $[q_w,q_v]=0$. For $v\neq w$, $e_w$ commutes with every $f_i$ ($i\in B$) and with $f_v$ by (\ref{eq:1.1}), hence with $q_v$. Simple root vectors with respect to distinct vertices in $W$ commute, and the simple root vectors with respect to distinct vertices in $B$ alos commute. Substitution into (\ref{eq:expanding}) gives
\begin{align}
	[X_w(\mathbf d),X_v(\mathbf d)]=0.
\end{align}
All relations have been verified, and the realization follows from Lemma~\ref{lem:2.3}.
\end{proof}

\section{Triangular normal form and diagram folding}
\label{sec3}

\subsection{Triangular normal form}

In this subsection, we retain the simply laced assumption and the bipartition used in
Theorem \ref{thm:2.5}.  All simple root vectors belong to the
same minimal nonzero nilpotent orbit, denoted by $\mathbb O_{\min}$. Let $\overline{\mathbb{O}_{\min}}$ be its closure in $\mathfrak g$, that is $\mathbb{O}_{\min}\cup\{0\}$.
The intersection $(e_i+\mathfrak{b}^{-})\cap\overline{\mathbb{O}_{\min}}$ is a closed affine subvariety of $\mathfrak g$ for each $i\in I$. From now on we will work on varieties, hence write $\mathbb{A}^{E}=\mathbb C^{E}$ for the affine space whose coordinates are the edge parameters.

Let $\mathcal T=\{ (y_i)_{i\in I}\}$ be the reduced closed affine variety defined by $y_i\in(e_i+\mathfrak b^-)\cap\overline{\mathbb O_{\min}}$ for every $i$ and $[y_i,y_j]=0$ whenever $i\neq j$ and $i\not\sim j$. That is,
\begin{equation}\label{eq:tupleset}
 \mathcal T=
 \left\{(y_i)_{i\in I}\mid
 \begin{array}{l}
 y_i\in(e_i+\mathfrak b^-)\cap\overline{\mathbb O_{\min}}
       \text{ for every }i,\\
 {}[y_i,y_j]=0\text{ whenever }i\ne j\text{ and }i\not\sim j
 \end{array}\right\}.
\end{equation}
Note that since $0\notin e_i+\mathfrak b^{-}$, one have $(e_i+\mathfrak b^-)\cap\overline{\mathbb O_{\min}}=(e_i+\mathfrak b^-)\cap{\mathbb O_{\min}}$.

We will use the following elementary observation on commutative algebras.
\begin{lemma}\label{eq:gradglobal}
Let $A$ and $C$ be finitely generated nonnegative-graded
commutative $\mathbb C$-algebras with $A_0=C_0=\mathbb C$, and suppose that $C$ is a polynomial ring in $n$ variables.  Write $A_+$ and $C_+$
for their ideals of positive degree.  If a graded $\mathbb C$-algebra homomorphism $\varphi:A\to C$ induces an isomorphism $
 A_+/A_+^2\overset{\sim}{\longrightarrow} C_+/C_+^2$, then $\varphi$ itself is an isomorphism.
\end{lemma}

\begin{proof}
By hypothesis, $\dim A_+/A_+^2=\dim_{\mathbb{C}}C_+/C_+^2=n$. Choose homogeneous elements $a_1,\ldots,a_n\in A_+$ whose classes form a basis of $A_+/A_+^2$.  Let $A'=\mathbb{C}[a_1,\cdots,a_n]$. It is obvious that $A_0\subseteq A'$. Suppose for $m>0$ that all homogeneous elements of $A$ with degree $<m$ belong to $A'$. Take a homogeneous element $a\in A$ with degree $m$. We can write
\begin{align}
	a+A_+^2=\sum_{i=1}^n\mu_i(a_i+A_{+}^2)\quad (\mu_i\in\mathbb C).
\end{align}
We may choose $\mu_i$'s such that $\mu_i\neq0$ only if the degree of $a_i$ equals $m$ since $a$ and $a_i$'s are all homogeneous. Then the difference $a-\sum_{i=1}^n\mu_ia_i$ is also homogeneous of degree $m$ and belongs to $A_{+}^2$. So  
\begin{align}
	a-\sum_{i=1}^n\mu_ia_i=\sum_{j}b_jc_j,
\end{align}
here the factors $b_j,c_j\in A_+$ may be chosen homogeneous with positive degrees and the sum of degrees of $b_j$ and $c_j$ equaling $m$. Applying the induction assumption to these $b_j$'s and $c_j$'s gives $a\in A'$. The induction on the degree shows that $A=A'$. The same argument proves that $\varphi(a_1)$, $\cdots$, $\varphi(a_n)$ generate $C$. We obtain  surjections
\begin{align}\label{eq:comiso}
	\mathbb{C}[t_1,\cdots,t_n]\longrightarrow A\overset{\varphi}{\longrightarrow} C,
\end{align}
where $t_1,\cdots,t_n$ are formal variables.
The kernel of this composition is a prime ideal since $C$ is a domain, and
it has height zero because the Krull dimension of $C$ equals $n$, thus is must be zero. Consequently, the composition (\ref{eq:comiso}) is an isomorphism, and so is $\varphi$.
\end{proof}

For $u\in U^{-}$ and $\mathbf d\in\mathbb A^{E}$, 
Theorem \ref{thm:2.5} shows that $\operatorname{Ad}(u)X_i(\mathbf d)$ is conjugate to $e_i$ and so belongs to $\overline{\mathbb{O}_{\min}}$. Since the adjoint action of $\mathfrak n^-$ strictly decreases the root height, $\operatorname{Ad}(u)$ preserves each affine space $e_i+\mathfrak b^{-}$. Moreover, the adjoint action of $u$ preserves the Lie bracket, so Theorem \ref{thm:2.5} gives
\begin{align}
	[\operatorname{Ad}(u)X_i(\mathbf d),\operatorname{Ad}(u)X_j(\mathbf d)]=0\quad\text{for }i\not\sim j.
\end{align}
By the polynomial dependence of the $X_i(\mathbf d)$ on $\mathbf d$ and the regularity if the adjoint action, we may define a morphism
\begin{align}\label{eq:Psi}
	\Psi:U^-\times\mathbb A^E\longrightarrow\mathcal T
	\quad\text{by }
	(u,\mathbf d)\longmapsto
	\bigl(\operatorname{Ad}(u)X_i(\mathbf d)\bigr)_{i\in I}.
\end{align}
In particular, $\Psi(1,\mathbf 0)=(e_i)_{i\in I}$.

For each $\beta\in \Phi^{+}$, fix a nonzero root vector $f_{\beta}\in\mathfrak g_{-\beta}$. For every $(y_i)_{i\in I}\in\mathcal T$ we can write
\begin{align}\label{eq:yi}
	y_i=e_i+\sum_{k\in I}\lambda_{k,i}h_k+\sum_{\beta\in\Phi^+}\mu_{\beta,i}f_\beta\quad\text{with} \;\;\lambda_{k,i},\mu_{\beta,i}\in\mathbb C.
\end{align}
We treat $\lambda_{k,i}$'s and $\mu_{\beta,i}$'s as the coordinate functions. The restrictions of the coordinate functions in (\ref{eq:yi}) generate the coordinate ring of $\mathcal{T}$, which is 
\begin{align}\label{eq:co1}
	\mathbb{C}[\mathcal T]=\mathbb{C}[\lambda_{k,i},\mu_{\beta,i}\mid i,k\in I,\;\beta\in\Phi^+ ]/\mathcal I.
\end{align}
Here $\mathcal I$  is the vanishing ideal of the set in (\ref{eq:tupleset}).
For any $(u,\mathbf d)\in U^{-}\times \mathbb A^{E}$ we write
\begin{align}
	&u=\exp(\sum_{\beta\in\Phi^{+}}\mu_\beta f_{\beta})\quad\text{with}\;\;\mu_\beta\in\mathbb C,\label{eq:uu}\\
	&\mathbf d=(d_{iw})_{\overline{iw}\in E}\quad\text{with}\;\;d_{iw}\in\mathbb C.
\end{align}
The exponential map $\exp:\mathfrak n^{-}\longrightarrow U^-$ and its inverse map $\log$ are polynomial maps. Hence the $\mu_\beta$'s and $d_{iw}$'s give $N+|E|$ independent global coordinate functions, and the coordinate ring
\begin{align}\label{eq:co2}
	\mathbb{C}[U^{-}\times \mathbb A^{E}]=\mathbb C[\mu_\beta,d_{iw}\mid \beta\in\Phi^{+},\;\overline{iw}\in E]
\end{align}
of $U^-\times \mathbb A^{E}$ is isomorphic to a polynomial ring in $N+|E|$ variables.

\begin{theorem}\label{thm:3.2}
The morphism $\Psi$
is an isomorphism of affine varieties.  Normalize the invariant
symmetric bilinear form $\kappa$ on $\mathfrak g$ by
$\kappa(e_i,f_i)=1$ for all $i\in I$, and let $pr_2:U^{-}\times\mathbb A^{E}\longrightarrow\mathbb A^{E}$ be the projection map. Then
\begin{equation}\label{eq:intripara}
 pr_2\circ\Psi^{-1}((y_i)_{i\in I})=
       \bigl(\kappa(y_i,y_j)\bigr)_{\overline{ij}\in E}.
\end{equation}
\end{theorem}

\begin{proof}
We will prove this theorem by applying Lemma \ref{eq:gradglobal} to the induced morphism
\begin{align}
	\Psi^*:\mathbb C[\mathcal{T}]\longrightarrow\mathbb{C}[U^{-}\times \mathbb A^{E}].
\end{align}

\quad

\emph{Step 1.} We first establish nonnegative gradings on the coordinate rings  such that $\Psi^*$ preserves the degree.
For $t\in T$, define the action of $T$ on $\mathcal T$ by
\begin{align}\label{eq:tact1}
	t\cdot(y_i)_{i\in I}=(\alpha_i(t)^{-1}\operatorname{Ad}(t)y_i)_{i\in I}.
\end{align}
The character $\alpha_i: T\longrightarrow\mathbb C^{\times}$ is surjective, so every nonzero scalar multiple of $e_i$ is conjugate to $e_i$ under $T$. Hence $\mathbb O_{\min}$ and its closure are stable under multiplication by nonzero scalars. In particular, $\alpha_i(t)^{-1}\operatorname{Ad}(t)e_i=e_i$, and $\operatorname{Ad}(t)$ also preserve $\mathfrak b^-$. Moreover, the adjoint action commutes with Lie bracket. Consequently, 
\begin{align}\label{eq:tactonT}
	t\cdot \mathcal T\subseteq \mathcal T\quad\text{and}\quad t\cdot (e_i)_{i\in I}=(e_i)_{i\in I}.
\end{align}
On the other hand, the torus $T$ acts on $U^-\times\mathbb A^{E}$ by the following formulas for $t\in T$.
\begin{align}
	t\cdot u&\:=tut^{-1}&(u\in U^-),\label{eq:tact2}\\
	(t\cdot\mathbf d)_{iw}&\:=\alpha_i(t)^{-1}\alpha_w(t)^{-1}d_{iw}&(\overline{iw}\in E).\label{eq:tact3}
\end{align}
Eqs. (\ref{eq:generators}) and (\ref{eq:tact1})-(\ref{eq:tact3}) give
\begin{align}\label{eq:prepsi}
	t\cdot\Psi(u,\mathbf d)=&\:(\alpha_i(t)^{-1}\operatorname{Ad}(t)\operatorname{Ad}(u)X_i(\mathbf d))_{i\in I}\nonumber\\
	=&\:(\operatorname{Ad}(tut^{-1})\alpha_i(t)^{-1}\operatorname{Ad}(t)X_i(\mathbf d))_{i\in I}\nonumber\\
	=&\:(\operatorname{Ad}(tut^{-1})X_i(t\cdot\mathbf  d))_{i\in I}\nonumber\\
	=&\:\Psi(t\cdot(u,\mathbf d)).
\end{align}
Thus $\Psi$ is $T$-equivalent.
Let $\upsilon=-\sum_{\gamma\in\Phi^{+}}\gamma^{\vee}=-2\rho^{\vee}$, where $\gamma^{\vee}$ is the positive coroot and $\rho^{\vee}$ is the half-sum of the positive coroots. This element determines a homomorphism of algebraic groups $\mathbb{C}^{\times}\longrightarrow T$, which we still denote by $\upsilon$. we have $\beta(\upsilon(s))=s^{\left\langle \beta,\upsilon\right\rangle }$ for any $s\in\mathbb C^{\times}$ and positive root $\beta\in\Phi^+$. In particular, $\alpha_i(\upsilon(s))=s^{-2}$ for every $i\in I$. 

Write $y_i$ as in (\ref{eq:yi}). By (\ref{eq:tact1}) we have
\begin{align}\label{eq:deg1}
	\upsilon(s)\cdot (y_i)_{i\in I}=&\:(e_i+\alpha_i(\upsilon(s))^{-1}\sum_{k\in I}\lambda_{k,i}h_k+\sum_{\beta\in\Phi^{+}}\mu_{\beta,i}\alpha_i(\upsilon(s))^{-1}\beta(\upsilon(s))^{-1}f_\beta)_{i\in I}\nonumber\\
	=&\:(e_i+s^{2}\sum_{k\in I}\lambda_{k,i}h_k+\sum_{\beta\in\Phi^{+}}\mu_{\beta,i}s^{2-\left\langle \beta,\upsilon\right\rangle }f_\beta)_{i\in I}.
\end{align}
Let 
\begin{align}\label{eq:grad1}
	\mathbb{C}[\mathcal{T}]_m=\{f\in\mathbb{C}[\mathcal{T}]\mid f(\upsilon(s)\cdot y)=s^mf(y)\text{ for any }s\in\mathbb{C}^{\times},\;y\in\mathcal{T}\}.
\end{align}
From (\ref{eq:deg1}) we see that the coordinate functions $\lambda_{k,i}$'s are of degree $2$, and coordinate functions $\mu_{\beta,i}$'s are of degree $2-\left\langle \beta,\upsilon\right\rangle >2$. These coordinate functions generate $\mathbb{C}[\mathcal{T}]$ by (\ref{eq:co1}), so we have a nonnegative grading
\begin{align}
	\mathbb{C}[\mathcal{T}]=\bigoplus_{m\in\mathbb N}\mathbb{C}[\mathcal{T}]_m
\end{align}
with $\mathbb{C}[\mathcal{T}]_0=\mathbb C$.

Write $u$ as in (\ref{eq:uu}). By (\ref{eq:tact2})-(\ref{eq:tact3}) we have
\begin{align}\label{eq:deg2}
	\upsilon(s)\cdot(u,\mathbf d)=(\exp(\sum_{\beta\in\Phi^{+}}\mu_\beta s^{-\left\langle \beta,\upsilon\right\rangle } f_{\beta}),s^4\mathbf d).
\end{align}
Let 
\begin{equation}\label{eq:grad2}
	\mathbb C[U^-\times \mathbb A^{E}]_m=\left\{
	f\in\mathbb C[U^-\times \mathbb A^{E}]\mid
	\begin{array}{l} f(\upsilon(s)\cdot(u,\mathbf d))=
		s^mf(u,\mathbf d)\\ \text{ for any }s\in\mathbb{C}^{\times}
		\text{ and }(u,\mathbf d)\in U^-\times\mathbb A^{E}
	\end{array}\right\}.
\end{equation}
Similarly, (\ref{eq:deg2}) gives a nonnegative grading
\begin{align}\label{eq:grad22}
	\mathbb C[U^-\times \mathbb A^{E}]=\bigoplus_{m\in\mathbb N}\mathbb C[U^-\times \mathbb A^{E}]_m.
\end{align}
with $\mathbb C[U^-\times \mathbb A^{E}]_0=\mathbb C$, the generators $\mu_{\beta}$'s are of degree $-\left\langle \beta,\upsilon\right\rangle >0$, and $d_{iw}$'s are of degree $4$. By (\ref{eq:prepsi}), $\Psi^*$ preserves these gradings.

\quad

\emph{Step 2.} Denote by $T_e\mathcal T$ the tangent space of $\mathcal T$ at $(e_i)_{i\in I}$. Next we prove $\dim_{\mathbb C} T_e\mathcal T\leqslant N+|E|$.

Take a tangent vector $v=(v_i)_{i\in I}\in T_{e}\mathcal T$.
The orbit $\mathbb O_{\min}$ is open in its closure and is smooth, so $v$ satisfies
\begin{align}
	v_i\in[\mathfrak g,e_i]\cap\mathfrak b^-\subseteq [\mathfrak n^-,e_i].
\end{align}
By differentiating the action of $t\in T$ given in (\ref{eq:tact1}) with properties (\ref{eq:tactonT}), we obtain a linear map $t:T_e\mathcal T\longrightarrow T_e\mathcal T$. Thus we can treat $T_e\mathcal T$ as a finite-dimensional $T$-module, which can be decomposed into weight spaces with respect to $T$. Since
\begin{align}
	\alpha_i(t)^{-1}\operatorname{Ad}(t)[f_\gamma,e_i]=\gamma(t)^{-1}[f_{\gamma},e_i],
\end{align}
all weights of tangent vectors are of the form $-\gamma$ with $\gamma\in\Phi^{+}$. For a vector of weight $-\gamma$, since $ \mathfrak g_{-\gamma}=\mathbb Cf_{\gamma}$, we have
\begin{equation}\label{nf:tangent-components}
 v_i=[c_if_\gamma,e_i]
\end{equation}
with some $c_i\in\mathbb C$. In particular, if $\gamma=\alpha_i$
is simple, then only the $i$-th component can be nonzero, and it is a
multiple of $h_i$.
Suppose now that $\gamma$ is not simple. Recall that each root has squared
length $2$ and the inner product of any two distinct positive root is at most $1$, the component in \eqref{nf:tangent-components} is nonzero exactly when $\gamma-\alpha_i\in \Phi^+$. Equivalently, the indices are in
\begin{align}
	I(\gamma):=\{i\in I\mid(\gamma,\alpha_i)=1\}.
\end{align}
Write $\gamma=\sum_{i\in I} n_i\alpha_i$, we obtain
\begin{align}
	2=(\gamma,\gamma)=\sum_{i\in I} n_i(\gamma,\alpha_i)
\end{align}
Since the $n_i$'s are nonnegative and the positive values of $(\gamma,\alpha_i)$ can only be $1$, this identity shows that $I(\gamma)$ is nonempty. If two vertices $i,j\in I(\gamma)$ satisfy $i\sim j$, then $\alpha_i+\alpha_j$ is a root of squared length two and
$(\gamma,\alpha_i+\alpha_j)=2$. Positive definiteness gives
$\gamma=\alpha_i+\alpha_j$, hence $I(\gamma)=\{i,j\}$, so the corresponding weight space of $T_e\mathcal T$ has dimension at most $2$.  Otherwise, every two distinct vertices
of $I(\gamma)$ are nonadjacent. For distinct $i,j\in I(\gamma)$, inearizing $[y_i,y_j]$ at $e$ gives
\begin{align}\label{eq:commu}
	0=[v_i,e_j]+[e_i,v_j]=(c_i-c_j)[[f_\gamma,e_i],e_j].
\end{align}
Since $(\gamma-\alpha_i,\alpha_j)=(\gamma,\alpha_j)=1$,
the property of root string gives $\gamma-\alpha_i-\alpha_j\in\Phi^+$.
Hence the last brackets $[f_\gamma,e_i]$ and $[[f_\gamma,e_i],e_j]$ are both nonzero. Eq. (\ref{eq:commu}) now forces $c_i=c_j$ for every such pair. Thus the corresponding weight space of $T_e\mathcal T$ has dimension at most $1$. Counting the positive roots $\gamma$ and the pairs $i\sim j$ gives
\begin{equation}\label{eq:tangentbound}
 \dim_{\mathbb C}T_{\mathbf e}\mathcal T\leqslant N+|E|.
\end{equation}

\quad

\emph{Step 3.} We will show that differentiating the morphism $\Psi$ at $(1,\mathbf 0)$ gives an isomorphism between tangent spaces. Let $T_{(1,\mathbf 0)}(U^-\times\mathbb A^{E})$ be the tangent space of $U^-\times\mathbb A^{E}$ at $(1,\mathbf 0)$. The differential at $(1,\mathbf 0)$ is the linear map
\begin{align}
	d\Psi_{(1,\mathbf 0)}:T_{(1,\mathbf 0)}(U^-\times\mathbb A^{E})\longrightarrow T_e\mathcal T.
\end{align}
Eq. (\ref{eq:tangentbound}) implies  $\dim_{\mathbb C}T_{\mathbf e}\mathcal T\leqslant\dim_{\mathbb C} T_{(1,\mathbf 0)}(U^-\times\mathbb A^{E})$.
It suffices to prove that $d\Psi_{(1,\mathbf 0)}$ is injective.

Note that
\begin{align}\label{eq:3.33}
	T_{(1,\mathbf 0)}(U^-\times\mathbb A^{E})\cong T_1U^-\times T_{\mathbf 0}\mathbb A^{E}\cong \mathfrak n^-\oplus T_{\mathbf 0}\mathbb A^{E},
\end{align}
The identification (\ref{eq:3.33}) gives the basis
\begin{align}\label{eq:bas}
	\{(f_\gamma,\mathbf 0)\mid\gamma\in\Phi^{+}\}\cup\{(0,\frac{\partial}{\partial d_{iw}})\mid\overline{iw}\in E\}.
\end{align}
For $\gamma\in\Phi^{+}$, the definition (\ref{eq:Psi}) gives
\begin{align}
	\Psi(\exp(xf_\gamma),\mathbf 0)=(\operatorname{Ad}(\exp(xf_{\gamma}))e_j)_{j\in I}=(e_j+x[f_\gamma,e_j]+O(x^2))_{j\in I},
\end{align}
here $x$ is one parameter. Differentiation this curve at $x=0$ yields
\begin{align}
	d\Psi_{(1,\mathbf 0)}(f_\gamma,\mathbf 0)=([f_\gamma,e_j])_{j\in I},
\end{align}
this is a nonzero vector of weight $-\gamma$ by the arguments in Step 2. 

For an edge $\overline{iw}\in E$ with $i\in B$ and $w\in W$. Let $\mathbf d_{iw}(x)$ be the one parameter curve on $\mathbb A^{E}$ such that the $iw$-th component is $x$, and the others all vanishes. Substitution into Eq. (\ref{eq:generators}) gives
\begin{align}
	X_w(\mathbf d_{iw}(x))=e_w+xf_i-\frac{x^2}{2}[f_i,[f_i,f_w]],\quad\text{and } X_v(\mathbf d_{iw}(x))=e_v\quad (v\in W\setminus\{w\}).
\end{align}
We deduce from (\ref{eq:Psi}) that the $w$-th component of $d\Psi_{(1,\mathbf 0)}(0,\frac{\partial}{\partial d_{iw}})$ is $f_i$ and the others are all $0$. Hence the weight of $d\Psi_{(1,\mathbf 0)}(0,\frac{\partial}{\partial d_{iw}})$ is $-\alpha_i-\alpha_w$, which agrees with that of $d\Psi_{(1,\mathbf 0)}(f_{\alpha_i+\alpha_w},\mathbf 0)$. Suppose there exist $a,b\in\mathbb C$ such that
\begin{align}\label{eq:3.38}
	ad\Psi_{(1,\mathbf 0)}(0,\frac{\partial}{\partial d_{iw}})+bd\Psi_{(1,\mathbf 0)}(f_{\alpha_i+\alpha_w},\mathbf 0)=0.
\end{align}
In (\ref{eq:3.38}), the $i$-th component is $b[f_{\alpha_i+\alpha_w},e_i]=0$. The bracket is nonzero, so $b=0$. The $w$-component then gives $af_i=0$, hence $a=0$. The vectors in $T_e\mathcal T$ with distinct weights are linearly independent. Thus the image of the basis in (\ref{eq:bas}) under $d\Psi_{(1,\mathbf 0)}$ are linearly independent. Consequently, $d\Psi_{(1,\mathbf 0)}$ is an injection. 

\quad

\emph{Step 4.} Finally, we are going to complete the proof. Let
\begin{align}\label{eq:maxideal}
	\mathfrak a_{(1,\mathbf 0)}=\{f\in\mathbb C[U^-\times \mathbb A^{E}]\mid f(1,\mathbf 0)=0\}\quad\text{and}\quad\mathfrak a_e=\{f\in\mathbb C[\mathcal T]\mid f(e)=0\}
\end{align}
be the maximal ideal at the points $(1,\mathbf 0)$ and $e$, respectively. From (\ref{eq:deg1}) and (\ref{eq:deg2}) we see
\begin{align}
	&\lim_{s\rightarrow 0}\upsilon(s)\cdot(y_i)_{i\in I}=(e_i)_{i\in I}\qquad ((y_i)_{i\in I}\in\mathcal T),\\
	& \lim_{s\rightarrow 0}\upsilon(s)\cdot(u,\mathbf d)=(1,\mathbf 0)\qquad ((u,\mathbf d)\in U^-\times\mathbb A^{E}).
\end{align}
Hence by (\ref{eq:grad1}) and (\ref{eq:grad2}) the maximal ideals are precisely
\begin{align}\label{eq:maxideal2}
	\mathfrak a_{(1,\mathbf 0)}=\bigoplus_{m>0}\mathbb C[U^-\times \mathbb A^{E}]_m\quad\text{and}\quad
	\mathfrak a_e=\bigoplus_{m>0}\mathbb C[\mathcal T]_m.
\end{align}
Taking the dual of the isomorphism $d\Psi_{(1,\mathbf 0)}$ we deduce that the induced morphism on the cotangent spaces
\begin{align}
	\Psi^*:\mathfrak a_e/\mathfrak a_e^2\longrightarrow\mathfrak a_{(1,\mathbf 0)}/\mathfrak a_{(1,\mathbf 0)}^2
\end{align}
is also an isomorphism. Eq. (\ref{eq:co2}) and the statement thereafter say that $\mathbb C[U^-\times\mathbb A^{E}]$ is isomorphic to a polynomial ring in $N+|E|$ variables. Applying Lemma~\ref{eq:gradglobal} to
$\Psi^*$ proves that $\Psi$ is an isomorphism. This proves the first assertion of the theorem.

Let edge $\overline{iw}\in E$ with $i\in B$ and $w\in W$. By invariance, $\kappa(e_i,\mathfrak g_{\beta})=0$ unless $\beta=-\alpha_i$. By
\eqref{eq:generators} we have
\begin{align}\label{eq:3.48}
	\kappa(X_i(\mathbf d),X_w(\mathbf d))=\kappa(e_i,d_{iw,f_i})=d_{iw}.
\end{align}
The invariant form $\kappa$ is preserved by adjoint action of $U^-$, hence
\eqref{eq:intripara} follows.
\end{proof}

The proof of Theorem \ref{thm:3.2} gives the following corollary.
\begin{corollary}\label{cor:prpt}
	Let $X_k(\mathbf d)$ be the generators defined in (\ref{eq:generators}), and let $T$ act on $\mathbb A^{E}$ by (\ref{eq:tact3}), then one has
	\begin{align}\label{eq:tact}
		\operatorname{Ad}(t)X_i(\mathbf d)=\alpha_i(t)X_i(t\cdot\mathbf d)
	\end{align}
	for any $t\in T$, $i\in I$ and $\mathbf d\in\mathbb A^{E}$.
	
	For each edge $\overline{ij}\in E$ with $i\in B$ and $j\in W$, the derivative at $\mathbf 0$ is given by
	\begin{align}\label{eq:der}
		\left.\frac{\partial X_k(\mathbf d)}{\partial d_{ij}}\right|_{\mathbf d=\mathbf 0}=\delta_{kj}f_i
	\end{align}
	for every $k\in I$.
\end{corollary}
\begin{proof}
	Taking $u=1$ in (\ref{eq:prepsi}) and using (\ref{eq:tact1}) gives
	\begin{align}
		(\alpha_i(t)^{-1}\operatorname{Ad}(t)X_i(\mathbf d))_{i\in I}=(X_i(t\cdot\mathbf d))_{i\in I}.
	\end{align} 
	Then (\ref{eq:tact}) follows.
	
	For the second assertion, by (\ref{eq:generators}) the linear term of $X_k(\mathbf d)-e_k$ is $0$ for $k\in B$, and is $\sum_{i\sim k}d_{ik}f_i$ for $k\in W$. Hence the derivative (\ref{eq:der}) follows by taking the coefficient of $d_{ij}$.
\end{proof}

Define $S:\mathbb A^{E}\longrightarrow \mathcal T$ by $S(\mathbf d)=(X_i(\mathbf d))_{i\in I}$.
For every $\mathbf d\in\mathbb A^{E}$, (\ref{eq:intripara}) and (\ref{eq:3.48}) imply
\begin{align}
	pr_2\circ \Psi^{-1}\circ S(\mathbf d)=pr_2\circ \Psi^{-1}((X_i(\mathbf d))_{i\in I})=(\kappa(X_i(\mathbf d),X_w(\mathbf d)))_{\overline{iw}}=\mathbf d.
\end{align}
Therefore, the map $S$ is a section of the epimorphism $pr_2\circ \Psi^{-1}:\mathcal T\longrightarrow \mathbb A^{E}$.

As an immediate application of Theorem \ref{thm:3.2},
consider the diagonal action of $U^-$ on $\mathcal T$ as $g\cdot (y_i)_{i\in I}=(\operatorname{Ad}(g)y_i)_{i\in I}$. Write $(y_i)_{i\in I}=\Psi(u,\mathbf d)$.
By (\ref{eq:Psi}),
\begin{align}\label{eq:u-act}
	g\cdot \Psi(u,\mathbf d)=(\operatorname{Ad}(g)\operatorname{Ad}(u)X_i(\mathbf d))_{i\in I}=\Psi(gu,\mathbf d).
\end{align}
Thus the diagonal action is free, namely, $g\cdot (y_i)_{i\in I}= (y_i)_{i\in I}$ only if $g=1$. Moreover, the orbit 
\begin{align}
	U^-\cdot(y_i)_{i\in I}=\Psi(U^{-},(\kappa(y_i,y_w))_{\overline{iw}\in E}).
\end{align}
Take $f\in \mathbb C[\mathcal T]$ that is invariant under the diagonal action of $U^-$. Then (\ref{eq:u-act}) yields
\begin{align}
	\Psi^*(f)(gu,\mathbf d)=\Psi^*(f)(u,\mathbf d) \quad \text{for any }g\in U^{-}.
\end{align}
Taking $g=u^{-1}$ gives
\begin{align}
	\Psi^*(f)(1,\mathbf d)=\Psi^*(f)(u,\mathbf d).
\end{align}
Hence $\Psi^*(f)\in\mathbb C[\mathbb A^{E}]$ and
\begin{align}
	f((y_i)_{i\in I})=\Psi^*(f)(1,(\kappa(y_i,y_w))_{\overline{iw}\in E}).
\end{align}
Consequently, every pullback along $pr_2\circ\Psi^{-1}$ is invariant by (\ref{eq:u-act}). 
In summary, we arrange these results in the following corollary.
\begin{corollary}\label{cor:3.4}
The diagonal action of $U^-$ on $\mathcal T$ is free. Its orbits
are precisely the fibers of $pr_2\circ\Psi^{-1}$. Its ring of $U^{-}$-invariant regular functions is
\begin{align}
	\mathbb C[\mathcal T]^{U^-}
	=\mathbb C[\kappa(y_i,y_j)\mid \overline{ij}\in E]
	\cong\mathbb C[\mathbb A^{E}].
\end{align}
\end{corollary}

The receding corollary shows that the edge parameters distinguish the $U^{-}$-orbit in $\mathcal T$. For the vertex generators of Proposition \ref{prop:vertex}, these edge parameters can be computed explicitly. 
\begin{corollary}\label{cor:3.5}
For $\mathbf a=(a_{i})_{i\in I}\in\mathbb A^{I}$, define $\mathbf d(\mathbf a)\in\mathbb A^{E}$ by $d_{jk}(\mathbf a)=-a_ja_k$ for $\overline{jk}\in E$.
There is a unique regular map $g:\mathbb A^I$ to $U^-$ such that
\begin{equation}\label{eq:3.55}
 e_i+a_i h_i-a_i^2f_i
     =\operatorname{Ad}(g(\mathbf a))X_i(\mathbf d(\mathbf a))
 \quad(i\in I).
\end{equation}
It satisfies $g(\mathbf 0)=1$. 
\end{corollary}

\begin{proof}
	Write $V_i(\mathbf a)=e_i+a_i h_i-a_i^2f_i$. Each $V_i(\mathbf a)$ belongs to $\mathbb O_{\min}$ by (\ref{eq:verui}). Proposition \ref{prop:vertex} gives $[V_i(\mathbf a),V_j(\mathbf a)]=0$ for $i\not\sim j$. Hence $(V_i(\mathbf a))_{i\in I}\in\mathcal T$ by (\ref{eq:tupleset}). By Theorem \ref{thm:3.2}, there exist unique $g(\mathbf a)\in U^-$ and $\mathbf d(\mathbf a)\in\mathbb A^{E}$ such that
	\begin{align}
		V_i(\mathbf a)=\operatorname{Ad}(g(\mathbf a))X_i(\mathbf d(\mathbf a))\quad (i\in I),
	\end{align}
	and for $j\sim k$,
	\begin{align}
		d_{jk}(\mathbf a)=&\:\kappa(V_j(\mathbf a),V_k(\mathbf a))=\kappa(e_j+a_jh_j-a_j^2f_j,e_k+a_kh_k-a_k^2f_k)\nonumber\\
		=&\:a_ja_k\kappa(h_j,h_k)=-a_ja_k.
	\end{align}
	Moreover, we obtain a map $\mathbb A^{I}\longrightarrow U^{-}$ by
	\begin{align}
		\mathbf a\longrightarrow (V_i(\mathbf a))_{i\in I}\overset{\Psi^{-1}}{\longrightarrow} (g(\mathbf a),\mathbf d(\mathbf a))\longrightarrow g(\mathbf a). 
	\end{align}
	The first arrow is polynomial, $\Psi^{-1}$ is regular by Theorem \ref{thm:3.2}, and the last arrow is the projection to the first factor, hence their composition is regular. Finally, $\Psi^{-1}((V_i(\mathbf 0))_{i\in I})=\Psi^{-1}((e_i)_{i\in I})=(1,\mathbf 0)$ gives $g(\mathbf 0)=1$.
\end{proof}

\subsection{Realization in non-simply laced types}
\label{sec3.2}

In this subsection, tildes $\sim$ denote objects attached to the non-simply laced Dynkin diagrams. Let $\sigma$ be the automorphism of the simply laced Dynkin diagrams listed below. we use the same symbol $\sigma$ for its lift to $G$ and its differential on $\mathfrak g$. Its action on the Chevalley generators is given by
\begin{align}\label{eq:sigma}
	\sigma(e_i)=e_{\sigma(i)},\quad\sigma(f_i)=f_{\sigma(i)},\quad\sigma(h_i)=h_{\sigma(i)}.
\end{align}
Write $\widetilde{I}$ and $\widetilde{E}$ for the sets of vertices and edges of the folded Dynkin diagram. In this subsection, capital letters $I,J,K\in\widetilde{I}$ are adopted to denote the orbits of vertices of the original Dynkin diagram. For each such orbit, we define the elements and the restricted root as follows.
\begin{equation}\label{eq:chegen}
 \widetilde e_{ I}=\sum_{i\in I} e_i,
 \qquad \widetilde  f_{I}=\sum_{i\in I}f_i,
 \qquad \widetilde h_{I}=\sum_{i\in I}h_i,
 \qquad \widetilde{\alpha}_{I}=\alpha_i|_{\mathfrak h^{\sigma}}
       \quad(i\in I).
\end{equation}
These are the simple Chevalley generators and simple roots of the
corresponding Lie algebra $\mathfrak{g}^{\sigma}$. Put $\widetilde{G}=(G^{\sigma})^{\circ}$ and $\widetilde{T}=(T^{\sigma})^{\circ}$. The torus $\widetilde{T}$ is a maximal torus of $\widetilde{G}$. The simple coroots corresponding to (\ref{eq:chegen}) are the sum $\sum_{i\in I}\alpha_i^{\vee}$. As characters of $\widetilde{T}$, we have $\widetilde{\alpha}_I=\alpha_i|_{\widetilde{T}}$ for $i\in I$.
\begin{center}
	\begin{tabular}{|c|cccc|}
		$\mathfrak g$ & $D_{r+1}$ ($r\geqslant 3$) & $A_{2r-1}$ ($r\geqslant 2$) & $E_6$ & $D_4$\\
		$\widetilde{\mathfrak g}=\mathfrak g^{\sigma}$
		& $B_r$ & $C_r$ & $F_4$ & $G_2$\\
		$|\sigma|$              & $2$ & $2$ & $2$ & $3$
	\end{tabular}
\end{center}
In each case the vertices
within a $\sigma$-orbit are pairwise nonadjacent, and the bipartition
used in Theorem \ref{thm:2.5} is stable under $\sigma$, namely, $\sigma B\subseteq B$ and $\sigma W\subseteq W$. In particular, the Cartan matrix is $\widetilde A=(\widetilde a_{IJ})$, and
\begin{equation}\label{eq:fold[]}
	[\widetilde e_{I},\widetilde f_{J}]=\delta_{IJ}\widetilde h_{I},
	\qquad [\widetilde h_{I},\widetilde e_{J}]=\widetilde a_{IJ}\widetilde e_{J},
	\qquad \widetilde a_{IJ}=\widetilde{\alpha}_{J}(\widetilde{h}_I)=\sum_{i\in I} a_{ij}\quad(j\in J).
\end{equation}
The last sum is independent of $j\in J$ by $\sigma$-invariance. The elements in each vertex orbit are pairwise nonadjacent, so $[\widetilde h_I,\widetilde e_I]=2\widetilde e_I$. 
We use the standard folding automorphism  \cite[Section 3.1]{BK2014}.

\quad

\quad

\begin{center}
	\begin{picture}(20,40)
		\put(-200,0){$(D_{r+1},\;B_r)$:}
		\put(-84,0){\circle{6}}
		\put(-42,0){\circle{6}}
		\put(0,0){\circle{6}}
		\put(42,0){\circle{6}}
		\put(42,42){\circle{6}}
		\put(84,0){\circle{6}}
		\put(-81,0){\line(1,0){36}}
		\multiput(-38,0)(3,0){12}{\line(1,0){1}}
		\put(3,0){\line(1,0){36}}
		\put(45,0){\line(1,0){36}}
		\put(42,3){\line(0,1){36}}
		\put(-100,8){\small$1\!=\!\sigma(1)$}
		\put(-60,-14){\small$2\!=\!\sigma(2)$}
		\put(-30,8){\small$r\!-\!2\!=\!\sigma(r\!-\!2)$}
		\put(20,-14){\small$r\!-\!1\!=\!\sigma(r\!-\!1)$}
		\put(68,8){\small$r\!=\!\sigma(r\!+\!1)$}
		\put(49,38){\small $r\!+\!1\!=\!\sigma(r)$}
	\end{picture}
	
\end{center}

\quad

\quad

\begin{center}
	\begin{picture}(20,40)
		\put(-200,0){$(A_{2r-1},\;C_r)$:}
		\put(-106,0){\circle{6}}
		\put(-64,0){\circle{6}}
		\put(-22,0){\circle{6}}  
		\put(20,0){\circle{6}}
		\put(62,0){\circle{6}}   
		\put(104,0){\circle{6}}
		\put(146,0){\circle{6}}
		\put(-103,0){\line(1,0){36}}
		\multiput(-61,0)(3,0){12}{\line(1,0){1}}
		\put(-19,0){\line(1,0){36}}
		\put(23,0){\line(1,0){36}}
		\multiput(65,0)(3,0){12}{\line(1,0){1}}
		\put(107,0){\line(1,0){36}}
		\put(-126,-14){\small$1\!=\!\sigma(2r\!-\!1)$}
		\put(-89,8){\small$2\!=\!\sigma(2r\!-\!2)$}
		\put(-49,-14){\small$r\!-\!1=\!\sigma(r\!+\!1)$}
		\put(4,8){\small$r\!=\!\sigma(r)$}
		\put(35,-14){\small$r\!+\!1\!=\!\sigma(r\!-\!1)$}
		\put(80,8){\small$2r\!-\!2\!=\!\sigma(2)$}
		\put(126,-14){\small$2r\!-\!1\!=\!\sigma(1)$}

	\end{picture}
	
\end{center}

\quad

\quad

\quad

\begin{center}
	\begin{picture}(20,40)
		\put(-200,0){$(E_6,\;F_4)$:}
		\put(-84,0){\circle{6}}
		\put(-104,-14){\small$1\!=\!\sigma(6)$}
		\put(-81,0){\line(1,0){36}}
		\put(-42,0){\circle{6}}
		\put(-62,8){\small$3\!=\!\sigma(5)$}
		\put(-39,0){\line(1,0){36}}
		\put(0,0){\circle{6}}\put(-18,-14){\small$4\!=\!\sigma(4)$}
		\put(0,3){\line(0,1){32}}
		\put(0,38){\circle{6}}
		\put(7,35){\small $2\!=\!\sigma(2)$}
		\put(3,0){\line(1,0){36}}
		\put(42,0){\circle{6}}
		\put(22,8){\small$5\!=\!\sigma(3)$}
		\put(45,0){\line(1,0){36}}
		\put(84,0){\circle{6}}
		\put(68,-14){\small$6\!=\!\sigma(1)$}
	\end{picture}	
\end{center}

\quad

\quad

\quad

\begin{center}
	\begin{picture}(20,40)
		\put(-200,0){$(D_4,\;G_2)$:}
		\put(-42,0){\circle{6}}\put(0,0){\circle{6}}\put(42,0){\circle{6}}\put(0,42){\circle{6}}
		\put(-39,0){\line(1,0){36}}\put(3,0){\line(1,0){36}}\put(0,3){\line(0,1){36}}
		\put(-72,8){\small$1\!=\!\sigma(4)$}
		\put(7,38){\small $3\!=\!\sigma(1)$}
		\put(-18,-14){\small$2\!=\!\sigma(2)$}
		\put(32,8){\small$4\!=\!\sigma(3)$}
	\end{picture}
	
\end{center}

\quad

\quad

For $\widetilde{\mathbf d}\in\widetilde{E}$ with $\widetilde d_{IJ}=\widetilde d_{JI}$ for the edge $\overline{IJ}\in\widetilde{E}$. Define $\mathbf d\in\mathbb C^{E}$ by $d_{ij}=\widetilde d_{IJ}$ for every edge $\overline{ij}\in E$  with $i\in I$ and $j\in J$.  Define the generators by
\begin{equation}\label{eq:foldgen}
 \widetilde X_I(\widetilde {\mathbf d})=\sum_{i\in I}X_i(\mathbf d).
\end{equation}
Here $X_i(\mathbf d)$ is defined in \eqref{eq:generators} for the original unfolded diagram of $\mathfrak g$. In particular, each $\widetilde X_I(\widetilde {\mathbf d})$ depends polynomially on $\widetilde{\mathbf d}$. The resulting analogues of Theorem \ref{thm:2.5}, corollary \ref{cor:prpt} and corollary \ref{cor:3.5} are as follows.
\begin{theorem}\label{thm:3.6}
For any non-simply laced $\widetilde{\mathfrak g}$ obtained by above diagram automorphism, the followings hold.
\begin{enumerate}
	\item For any choice of folded edge parameters $\widetilde d_{IJ}\in \mathbb C$, the assignment $x_I\mapsto \widetilde X_I(\widetilde {\mathbf d})$ gives a realization of $\mathcal L_{\mathbb C}(\widetilde A;\widetilde{ \mathbf b})$
	in $\widetilde {\mathfrak g}$ with parameters
	\begin{equation}\label{eq:bIJ}
		\widetilde b_{IJ}=\widetilde b_{JI}=-\widetilde a_{JI}\widetilde d_{IJ}
		\quad\text{whenever }\widetilde a_{IJ}=-1.
	\end{equation}
	Its image has dimension $|\widetilde{\Phi}^+|$ and is complementary to $\widetilde{\mathfrak b}^{-}$ in $\widetilde{\mathfrak g}$.
	\item There is a regular map $\widetilde g:\mathbb A^{\widehat{I}}\longrightarrow\widetilde{U}^{-}$ such that
	\begin{align}
		\widetilde e_I+\widetilde a_I\widetilde  h_I-\widetilde a_I^2\widetilde f_I=\operatorname{Ad}(\widetilde g(\widetilde {\mathbf a}))\widetilde X_I(\widetilde {\mathbf d}(\widetilde{ \mathbf a}))
	\end{align}
	for all vertex parameters $\widetilde {\mathbf a}=(\widetilde a_I)_{I\in\widetilde{I}}$ and $I\in\widetilde{I}$.
	Here $\widetilde{\mathbf{d}}(\widetilde {\mathbf a})\in\mathbb A^{\widetilde E}$ is defined by $\widetilde d_{IJ}(\widetilde{ \mathbf a})=-\widetilde a_I\widetilde a_J$. Moreover, the map satisfies $\widetilde g(\widetilde {\mathbf 0})=\widetilde 1$.
	\item If $I\subset B$ and $J\subset W$ with $I\sim J$, the derivative at $\widetilde {\mathbf 0}$ in the direction $\widetilde d_{IJ}$ changes only the $J$-th generator, more precisely,
	\begin{equation}\label{eq:foldder}
		\left.\frac{\partial \widetilde X_K(\widetilde {\mathbf d})}{\partial \widetilde d_{IJ}}\right|_{\widetilde {\mathbf d}=\widetilde {\mathbf 0}}
		=-\delta_{KJ}\widetilde a_{JI}\widetilde f_I.
	\end{equation}
	\item For the adjoint action of the maximal torus $\widetilde T$, one has
	\begin{align}\label{eq:foldTact}
		\operatorname{Ad}(\widetilde t)\widetilde X_I(\widetilde {\mathbf d})
		=\widetilde {\alpha}_I(\widetilde t)\widetilde X_I( \widetilde t\cdot \widetilde {\mathbf d})\quad\text{with }\widetilde t\cdot \widetilde {\mathbf d}=(\widetilde {\alpha}_I(\widetilde t)^{-1}\widetilde \alpha_J(\widetilde t)^{-1}\widetilde d_{IJ})_{\overline{IJ}\in \widetilde E}
	\end{align}for $\widetilde t\in \widetilde T$.
\end{enumerate}
\end{theorem}

\begin{proof}
Since $d_{ij}=d_{\sigma(i)\sigma(j)}$,
by (\ref{eq:generators}) and (\ref{eq:sigma}) we have
\begin{align}
	\sigma(X_i(\mathbf d))=X_{\sigma(i)}(\mathbf d).
\end{align}
Since $\sigma$ permutes the vertices in $I$, summing over $i\in I$ and (\ref{eq:foldgen}) give
\begin{align}\label{eq:3.68}
	\sigma(\widetilde X_I(\widetilde {\mathbf d}))=\widetilde X_I(\widetilde {\mathbf d}).
\end{align}
Hence $\widetilde X_I(\widetilde {\mathbf d})\in\widetilde{\mathfrak{g}}$.

For any $\widetilde{ \mathbf a}\in\mathbb A^{\widetilde{I}}$, set $a_i=\widetilde a_I$ for each $i\in I$. Corollary \ref{cor:3.5} provides an element $g(\mathbf{a})\in U^-$ such that
\begin{align}\label{eq:vere}
	e_i+a_i h_i-a_i^2f_i
	=\operatorname{Ad}(g(\mathbf a))X_i(\mathbf d(\mathbf a))\quad \text{with}\quad d_{jk}(\mathbf a)=-a_j a_k\text{ for }\overline{jk}\in E.
\end{align}
Applying $\sigma$ to (\ref{eq:vere}) yields
\begin{align}
	e_{\sigma(i)}+a_ih_{\sigma(i)}-a_i^2f_{\sigma(i)}=\operatorname{Ad}(\sigma(g(\mathbf a)))X_{\sigma(i)}(\mathbf d(\mathbf a)).
\end{align}
Since $a_{\sigma(i)}=a_i$, the uniqueness in Corollary \ref{cor:3.5} forces $\sigma(g(\mathbf a))=g(\mathbf a)$.
For the complex unipotent group $U^-$, the exponential map and logarithm map are inverse polynomial maps between the group and its Lie algebra $\mathfrak n^-$. They commute with $\sigma$, so
\begin{align}
	\widetilde{U}^{-}=(U^-)^{\sigma}=\exp ((\mathfrak n^{-})^{\sigma})=\exp(\widetilde{\mathfrak n}^{-}).
\end{align}
Now we can write $\widetilde{g}(\widetilde{\mathbf a})=g(\mathbf a)$ as an element in $\widetilde{U}^{-}$. Summing the equation in (\ref{eq:vere}) over $i\in I$ gives
\begin{align}
	\widetilde e_I+\widetilde a_I \widetilde h_I-\widetilde a_I^2\widetilde f_I
	=\operatorname{Ad}(\widetilde g(\widetilde{\mathbf a}))\widetilde X_I(\widetilde{\mathbf d}(\widetilde{\mathbf a})).
\end{align}
Then the regularity and the equality $\widetilde{g}(\widetilde{0})=\widetilde{1}$ follow from Corollary \ref{cor:3.5}. This proves (ii).

To prove $(i)$, first assume that $\widetilde{d}_{IJ}$ is nonzero for every edge $\overline{IJ}$. Start at one chosen vertex $I$ and assign it an arbitrary nonzero value $\widetilde{a}_I$. Set $\widetilde{a}_J=-\widetilde{d}_{IJ}/\widetilde{a}_I$ successively along the edges of the folded Dynkin diagram. Since the diagram is a tree, we obtain vertex parameters $\widetilde{\mathbf a}$ with $\widetilde d_{IJ}=-\widetilde{a}_I\widetilde{a}_J$ on all edges $\overline{IJ}$. Put $\widetilde{b}_{IJ}=\widetilde{a}_{IJ}\widetilde{a}_{JI}\widetilde{d}_{IJ}$ on edge $\overline{IJ}\in\widetilde{E}$ and $\widetilde{b}_{IJ}=0$ otherwise.
The conjugation established in (ii) and Proposition \ref{prop:vertex} implies that the elements $\widetilde{X}_I(\widetilde{\mathbf d})$'s satisfy the generalized Serre relations (\ref{eq:relations}). In particular, choosing $\widetilde{a}_{IJ}=-1$ we have
\begin{align}
	(\operatorname{ad} \widetilde{X}_I(\widetilde{\mathbf d}))^{1-\widetilde{a}_{IJ}}\widetilde{X}_J(\widetilde{\mathbf d})=&\:-2\delta_{\widetilde{a}_{IJ},-1}\widetilde{a}_{JI}\widetilde{a}_I\widetilde{a}_J\widetilde{X}_I(\widetilde{\mathbf d})\nonumber\\
	=&\:2\delta_{\widetilde{a}_{IJ},-1}\widetilde{a}_{JI}\widetilde{d}_{IJ}\widetilde{X}_I(\widetilde{\mathbf d})\nonumber\\
	=&\:-2\delta_{\widetilde{a}_{IJ},-1}\widetilde{b}_{IJ}\widetilde{X}_I(\widetilde{\mathbf d}),
\end{align}
Fix a basis of $\widetilde{\mathfrak g}$. By (\ref{eq:generators}) and (\ref{eq:foldgen}), the coordinate of each $\widetilde{X}_I(\widetilde{\mathbf d})$ is a polynomial in $\widetilde{\mathbf d}$. By the bilinearity of Lie bracket, the coordinates of 
\begin{align}\label{eq:van}
	(\operatorname{ad} \widetilde{X}_I(\widetilde{\mathbf d}))^{1-\widetilde{a}_{IJ}}\widetilde{X}_J(\widetilde{\mathbf d})+2\delta_{\widetilde{a}_{IJ},-1}\widetilde{b}_{IJ}\widetilde{X}_I(\widetilde{\mathbf d})
\end{align}
is polynomial in $\widetilde{\mathbf d}$ as well. By the proved assertion (ii) and Proposition \ref{prop:vertex}, the formula (\ref{eq:van}) vanishes on the $(\mathbb A\setminus\{0\})^{\widetilde E}$ which is dense in $\mathbb A^{\widetilde{E}}$ in Zariski topology, so (\ref{eq:van}) also vanishes on the whole affine space $\mathbb A^{\widetilde{E}}$. Moreover, $\widetilde{X}_I(\widetilde{d})-\widetilde{e}_I\in\widetilde{\mathfrak n}^-$ by (\ref{eq:generators}), (\ref{eq:foldgen}) and (\ref{eq:3.68}).
Now assertion $(i)$ follows from Lemma \ref{lem:2.3}.

By (\ref{eq:generators}) and (\ref{eq:foldgen}), we have
\begin{align}
	\widetilde{X}_K(\widetilde{\mathbf d})=\begin{cases}
		\sum\limits_{k\in K}e_k, &K\subset B,\\
		\sum\limits_{k\in K}(e_k+\sum\limits_{l\sim k}d_{lk}f_l+O(\mathbf d^2)),&K\subset W,
	\end{cases}
\end{align}
here $O(\mathbf d^2)$ denotes the term of total degree at least $2$ in the edge parameter $\mathbf d$. Fix adjacent vertices $I,J\in\widetilde{I}$ with $I\subseteq B$ and $J\subseteq W$.
The derivative of $\widetilde{X}_K(\widetilde{\mathbf d})$ is zero when $K\subseteq B$. For $K\subseteq W$ we have
\begin{align}\label{eq:deri}
	\left.\frac{\partial \widetilde X_K(\widetilde {\mathbf d})}{\partial \widetilde d_{IJ}}\right|_{\widetilde{\mathbf d}=\widetilde{\mathbf 0}}=\sum\limits_{i\in I,j\in J\atop i\sim j}\left.\frac{\partial (\sum\limits_{k\in K}\sum\limits_{l\sim k}d_{lk}f_l)}{\partial d_{ij}}\right|_{\mathbf d=\mathbf 0}=\sum\limits_{i\in I,j\in J\atop i\sim j}\sum\limits_{k\in K}\sum\limits_{l\sim k}\delta_{il}\delta_{kj}f_l=\delta_{KJ}\sum\limits_{j\in J}\sum\limits_{i\in I,\atop i\sim j}f_i
\end{align}
For fixed $i\in I$, the number of its neighbors in in $J$ is $-\sum_{j\in J}a_{ji}=-\widetilde{a}_{JI}$ by (\ref{eq:fold[]}). Summing over these neighbors firstly in (\ref{eq:deri}), we deduce
\begin{align}
	\left.\frac{\partial \widetilde X_K(\widetilde {\mathbf d})}{\partial \widetilde d_{IJ}}\right|_{\widetilde{\mathbf d}=\widetilde{\mathbf 0}}=\delta_{KJ}\sum_{i\in I}\sum_{i\sim j,\atop j\in J}f_i=-\delta_{KJ}\widetilde{a}_{JI}\sum_{i\in I}f_i=-\delta_{KJ}\widetilde{a}_{JI}\widetilde f_I.
\end{align}
This proves (iii).

Finally, take arbitrary $\widetilde{t}\in\widetilde{T}$. For $i\in I$ we have $\alpha_i|_{\widetilde{T}}(\widetilde{t})=\widetilde{\alpha}_I(\widetilde{t})$. Summing the formula (\ref{eq:tact}) over $i\in I$ gives (\ref{eq:foldTact}). This completes the proof.
\end{proof}

For clarity, the correspondence between the multiplicity on
an edge in $\widetilde{E}$ and the electrical presentation parameter $\widetilde{\mathbf b}$ is
\begin{equation}\label{eq:mult}
 \begin{array}{c|ccc}
 \text{edge}&\text{single}&\text{double}&\text{triple}\\ \hline \\
 \widetilde b_{IJ}&\widetilde d_{IJ}&2\widetilde d_{IJ}&3\widetilde d_{IJ}\\ 
 \end{array}
\end{equation}
Since $\widetilde{\mathbf d}$ can be chosen arbitrarily, every parameter $\widetilde{\mathbf b}$ appears in a realization $\mathcal L_{\mathbb C}(\widetilde{A},\widetilde{\mathbf b})$.
The choice $\widetilde a_{IJ}=-1$ in \eqref{eq:bIJ} is essential.
For example, for the folding $D_4\rightsquigarrow G_2$, let $I= B$ be the singleton consisting of the central vertex
and $J=W$ be the orbit of three leaves. Then
$\widetilde a_{IJ}=-1$, $\widetilde a_{JI}=-3$, and
\begin{align}
	\widetilde X_I(\widetilde{\mathbf d})=\widetilde e_I,\qquad \widetilde X_J(\widetilde{\mathbf d})=\widetilde e_J+3\widetilde d_{IJ}\widetilde f_I,
	\qquad (\widetilde b_{IJ}=3\widetilde d_{IJ}).
\end{align}

\begin{remark}
	The realization of generalized electrical Lie algebras in Theorem \ref{thm:3.6}(i) extends to any commutative $\mathbb C$-algebra $R$ as depicted in Section \ref{sec2}. Indeed, if $\widetilde{\mathbf d}\in R^{\widetilde{E}}$, the generators $\widetilde{X}_I(\widetilde{\mathbf d})$'s are defined over $R$ and satisfy the generalized Serre relations over $R$. By Lemma \ref{lem:2.3}, they give an injective $R$-Lie algebra homomorphism into $R\otimes_{\mathbb{C}}\widetilde{\mathfrak g}$. Its image is free of rank $|\widetilde{\Phi}^+|$, and is complementary to $R\otimes_{\mathbb C}\widetilde{\mathfrak b}^-$.
\end{remark}

\section{Grassmannian realization of the model wonderful variety}
\label{sec4}

\subsection{Support and normalizer}

In the remaining of the paper, we omit tildes $\sim$ on notations introduced in Section \ref{sec3.2} in the non simply laced case since there will not be confusions any more. Retain the generators constructed in Theorem \ref{thm:2.5} for simply laced types and those of Theorem \ref{thm:3.6} in non-simply laced types, and denote them uniformly by $\{X_i(\mathbf d)\mid i\in I\}$. For non simply laced case, we also retain the bipartition $I=B\sqcup W$ of the construction, which satisfies (\ref{bipa1}) and (\ref{bipa2}).  
Let $\mathfrak l_{\mathbf d}$ be the Lie subalgebra of $\mathfrak g$ generated by $X_i(\mathbf d)$. It is the image of realization of the electrical presentation $\mathcal L_\mathbb{C}(A;\mathbf b(\mathbf d))$, where $b_{ij}(\mathbf d)=a_{ij}a_{ji}d_{ij}$ for $i\sim j$ and $b_{ij}(\mathbf d)$ for $i\not\sim j$.

Let $Z(G)$ be the center og $G$, denote $G_{\mathrm{ad}}=G/Z(G)$, and let $T_{\mathrm{ad}}$ be the image of $T$ under the quotient map $G\longrightarrow G_{\mathrm{ad}}$. Since $Z(G)\subseteq T$, the induced map $T_{\mathrm{ad}}\rightarrow T/Z(G)$  is an isomorphism.
Write $r=\operatorname{rank}\mathfrak g=\dim_{\mathbb C}\mathfrak h$ and $N=|\Phi^+|=\dim_{\mathbb C} \mathfrak n^+=\dim_{\mathbb C} \mathfrak n^-$.
Thus $|I|=r$ and $|E|=r-1$. We fix a bipartition $I=B\sqcup W$ satisfying (\ref{bipa1})-(\ref{bipa2}) in this section.
 For an edge $\overline{ij}\in E$ set
\begin{align}
	\varsigma_{ij}=\alpha_i+\alpha_j.
\end{align}

We collect some identities for the generators $X_i(\mathbf d)$ with $\mathbf d\in\mathbb A^{E}$ that will play important role.
\begin{eqnarray}
  &X_i(\mathbf d)-e_i\in\mathfrak n^-,
       \qquad X_i(\mathbf 0)=e_i, \label{eq:4.2}\\
  &\operatorname{Ad}(t)X_i(\mathbf d)
       =\alpha_i(t)X_i(t\cdot\mathbf d)\quad
       \text{with }t\cdot\mathbf d=(\varsigma_{ij}(t)^{-1}d_{ij})_{\overline{ij}\in E}.
       \label{eq:4.3}
\end{eqnarray}
Both identities (\ref{eq:4.2}) follow from (\ref{eq:generators}) and (\ref{eq:foldgen}) directly.
Eq. (\ref{eq:4.3}) is the equivalence identity of Corollary \ref{cor:prpt} in simply laces types and of Theorem \ref{thm:3.6} (iv) in non-simply laces types.
For an edge $\overline{iw}\in E$ with $i\in B$ and $w\in W$, Corollary \ref{cor:prpt} and Theorem \ref{thm:3.6} (iii) give the derivative formulas
\begin{equation}\label{eq:derivative}
  \left.\frac{\partial X_w}{\partial d_{iw}}\right|_{\mathbf 0}
       =-a_{wi} f_i,\qquad
  \left.\frac{\partial X_j}{\partial d_{iw}}\right|_{\mathbf 0}=0
       \quad(j\ne w).
\end{equation}

The Grassmannian $\operatorname{Gr}_N(\mathfrak g)$ is the projective variety of all $N$-dimensional complex linear subspaces of $\mathfrak g$. Under the Plücker embedding, a subspace $L\in \operatorname{Gr}_N(\mathfrak g)$ with basis $v_1,\cdots,v_N$ maps to the point $[v_1\wedge\cdots\wedge v_N]\in\mathbb P(\bigwedge^N\mathfrak g)$. A change of basis multiplies the wedge by its nonzero determinant and hence fix this point.

\begin{proposition}\label{prop:regular}
	The assignment $Q:\mathbb A^{E}\longrightarrow \operatorname{Gr}_N(\mathfrak g)$ by $\mathbf d\mapsto \mathfrak l_{\mathbf d}$ is a regular morphism.
\end{proposition}

\begin{proof}
	The construction and Lemma \ref{lem:2.3} give
	\begin{align}\label{eq:dimld}
		\dim\mathfrak l_{\mathbf d}=N
	\end{align}
	for every $\mathbf d\in\mathbb A^{E}$, so $Q$ is well defined. Moreover, its image lies in the standard affine chart 
	\begin{align}\label{eq:openchart}
		\Omega=\{L\in\operatorname{Gr}_N(\mathfrak g)\mid L\oplus\mathfrak b^-=\mathfrak g\}.
	\end{align}
	With respect to $\mathfrak g=\mathfrak n^+\oplus\mathfrak b^-$, 
	the chart $\Omega$ is identified with $\operatorname{Hom}_{\mathbb C}(\mathfrak n^+,\mathfrak b^-)$ by correspondence between the linear map and its graph. It suffices to show that the linear map whose graph is $\mathfrak l_{\mathbf d}$ has matrix with entries being polynomials in $\mathbf d$. 
	
	Choose homogeneous Lie polynomials $P_1,\cdots, P_N$ in $|I|$ variables whose evaluations at $(e_i)_{i\in I}$ form a basis of $\mathfrak n^+$. We may reorder them such that the root height of the basis does not decrease. By Lemma \ref{lem:2.3}, the evaluations of these Lie polynomials at $(X_i(\mathbf d))_{i\in I}$ form a basis of $\mathfrak l_{\mathbf d}$.
	
	Use the ordered basis $P_k((e_i)_{i\in I})$ ($1\leqslant k\leqslant N)$ of $\mathfrak n^+$ and fix a basis of $\mathfrak b^-$. Under such bases the coordinate columns of the basis $P_k((X_i(\mathbf d))_{i\in I})$ ($1\leqslant k\leqslant N)$ of $\mathfrak l_{\mathbf d}$ form the block matrix
	\begin{align}\label{eq:4.7}
		\begin{pmatrix}
			A(\mathbf d)\\ B(\mathbf d)
		\end{pmatrix},
	\end{align}
	with the blocks $A(\mathbf d)$ and $B(\mathbf d)$ corresponding to $\mathfrak n^{+}$ and $\mathfrak b^-$, respectively.
	Since each $X_i(\mathbf d)$ depend polynomially on $\mathbf d$ and the Lie bracket is bilinear, the entries of both blocks $A(\mathbf d)$ and $B(\mathbf d)$ are polynomials in $\mathbf d$.
	The grading in Lemma \ref{lem:2.3} shows that the projection of $P_k((X_i(\mathbf d))_{i\in I})-P_k((e_i)_{i\in I})$ to $\mathfrak n^{+}$ is a linear combination of basis vectors of strictly lower height. Hence $A(\mathbf d)$ is upper unitriangular. In particular $\det A(\mathbf d)=1$, so the entries of $A(\mathbf d)^{-1}$ are also polynomials in $\mathbf d$. The linear map $\mathfrak n^+\longrightarrow\mathfrak b^-$ with graph $\mathfrak l_{\mathbf d}$ has matrix $B(\mathbf d)A(\mathbf d)^{-1}$, of which all entries are polynomials in $\mathbf d$, so the map $Q$ is regular.
\end{proof}

For a subset $E'\subseteq E$, put
\begin{align}
	\mathfrak t_{E'}=\bigcap_{\overline{ij}\in E'}\ker
	(\varsigma_{ij}:\mathfrak h\longrightarrow\mathbb C).
\end{align}
The empty intersection is $\mathfrak t_\emptyset=\mathfrak h$.
The support of an edge parameter $\mathbf d\in\mathbb A^{E}$ is
\begin{align}
	S(\mathbf d)=\{\overline{ij}\in E\mid d_{ij}\neq0\}.
\end{align}
The intersection indexed by the empty set is $\mathfrak h$.

We claim that $\varsigma_{ij}$'s are linearly independent.
Assume that there exists coefficient $c_{ij}$ satisfying
\begin{align}
	\sum_{\overline{ij}\in E}c_{ij}\varsigma_{ij}=0.
\end{align}
It can be converted to a linear relation among simple roots $\alpha_i$ with coefficient $\sum_{j\sim i}c_{ij}$, where the coefficients must vanish since simple roots are linearly independent. If $i$ has exactly one neighbor $j$, this gives $c_{ij}=0$. Repeatedly removing these vertices with one neighbor shows that all $c_{ij}$'s are zero, the claim follows. Hence
\begin{equation}  \label{eq:dimtE}
  \dim\mathfrak t_{E'}=\dim_{\mathbb C} \mathfrak h-|E'|=r-|E'|.
\end{equation}

\begin{lemma}\label{lem:Torb}
	Let $T$ act on $\mathbb A^{E}$ by (\ref{eq:4.3}).
	The two points of $\mathbb A^{E}$ lie in the same $T$-orbit if and only they have the same support. For each $S\subseteq E$, the set of points with support $S$ is the $T$-orbit of $\mathbf 1_{S}$, whose coordinates are $1$ on $S$ and $0$ on $E\setminus S$.
\end{lemma}
\begin{proof}
	  Since $\varsigma_{ij}(t)=\alpha_i(t)\alpha_j(t)$ is nonzero, the action of $T$ on $\mathbb A^{E}$ preserves the support. Conversely, for $S\subseteq E$ we consider the homomorphism of algebraic groups
	  \begin{align}\label{eq:mapT}
	  	T\longrightarrow (\mathbb C^{\times})^S\quad\text{by}\quad
	  	t\longmapsto(\varsigma_{ij}(t))_{\overline{ij}\in S}.
	  \end{align}
	  Its differential at the unit is the linear map
	  \begin{align}\label{eq:maph}
	  	\mathfrak h\longrightarrow \mathbb C^S \quad\text{by}\quad h\longmapsto (\varsigma_{ij}(h))_{\overline{ij}\in S}.
	  \end{align}
	  By the linear independence of $\varsigma_{ij}$'s, the map (\ref{eq:maph}) is surjective. This implies that the image of the homomorphism (\ref{eq:mapT}) is a closed subgroup of $(\mathbb C^{\times})^S$ with dimension $|S|$, so (\ref{eq:mapT}) is surjective. If $\mathbf d$ and $\mathbf d'$ have the same support $S$, we can choose $t\in T$ such that $\varsigma_{ij}(t)=d_{ij}^{-1}d_{ij}'$ for every $\overline{ij}\in S$. Eq. (\ref{eq:4.3}) gives $\mathbf d=t\cdot \mathbf d'$, proving the first assertion. The second assertion then follows from the first one.
\end{proof}

For a subspace $V\subset\mathfrak g$, its normalizer in $\mathfrak g$ is defined by
\begin{align}
	\mathcal N_{\mathfrak g}(V)=\{x\in\mathfrak g\mid [x,V]\subseteq V\}.
\end{align}
For a subset $W\subset\mathfrak g$, its stabilizer in $G$ is defined by
\begin{align}\label{eq:stabW}
	\operatorname{Stab}_G(W)=\{g\in G\mid \operatorname{Ad}(g)W=W\}.
\end{align}
If, moreover, $W$ is a subspace of $\mathfrak g$, then the stabilizer $\operatorname{Stab}_G(W)$ has Lie algebra $\mathcal N_{\mathfrak g}(W)$.
\begin{lemma}\label{lem:nor}
For every $\mathbf d\in\mathbb A^{E}$, the normalizer of $\mathfrak l_{\mathbf d}$ is
\begin{equation}
  \mathcal N_{\mathfrak g}(\mathfrak l_{\mathbf d})
    =\mathfrak l_{\mathbf d}\rtimes\mathfrak t_{S(\mathbf d)}.
  \label{eq:normalizer}
\end{equation}
In particular, its dimension is $N+r-|S(\mathbf d)|$.
\end{lemma}

\begin{proof}
By Lemma \ref{lem:2.3}, we have $\mathfrak g=\mathfrak l_{\mathbf d}\oplus\mathfrak b^-$. Since $\mathfrak l_{\mathbf d}$ itself is contained in its normalizer, it suffices to show that $\mathcal N_{\mathfrak g}(\mathfrak l_{\mathbf d})\cap\mathfrak b^-=\mathfrak t_{S(\mathbf d)}$.

For $h\in\mathfrak t_{S(\mathbf d)}$ and $s\in\mathbb C$,
\begin{align}
	\exp(sh)\cdot\mathbf d=(\varsigma_{ij}(\exp(sh))^{-1}d_{ij})_{\overline{ij}\in E}=(e^{-s\varsigma_{ij}(h)}d_{ij})_{\overline{ij}\in E}=\mathbf d.
\end{align}
The last equality holds because $d_{ij}=0$ when $\overline{ij}\in E\setminus S(\mathbf d)$ and $\varsigma_{ij}(h)=0$ when $\overline{ij}\in S(\mathbf d)$. Now Eq. (\ref{eq:4.3}) gives
\begin{align}
	\operatorname{Ad}(\exp(sh))X_i(\mathbf d)=\alpha_i(\exp(sh))X_i(\mathbf d)
\end{align}
for all $i\in I$. Differentiating at $s=0$ gives
\begin{align}\label{eq:hact}
	[h,X_i(\mathbf d)]=\alpha_i(h)X_i(\mathbf d).
\end{align} 
Thus, $\mathfrak t_{S(\mathbf d)}$ normalizes $\mathfrak l_{\mathbf d}$.

Conversely, take an arbitrary element in $\mathcal N_{\mathfrak g}(\mathfrak l_{\mathbf d})\cap\mathfrak b^-$, and write it as $h+v$ with $h\in\mathfrak h$ and $v\in \mathfrak n^-$. Since $X_i(\mathbf d)\in e_i+\mathfrak b^-$, the only component with positive root height in the bracket $[h+v,X_i(\mathbf d)]$ is $\alpha_i(h)e_i$. But $\alpha_i(h)X_i(\mathbf d)$ also has $\alpha_i(h)e_i$ as its component of positive root height. The isomorphism in (\ref{eq:isophin}) then implies
\begin{align}\label{eq:hvact}
	[h+v,X_i(\mathbf d)]=\alpha_i(h)X_i(\mathbf d).
\end{align}
For each edge $\overline{ij}\in S(\mathbf d)$, order the vertices $i$, $j$ such that $a_{ij}=-1$. Applying $\operatorname{ad}(h+v)$ to the generalized Serre relation
\begin{align}
	[X_i(\mathbf{d}),[X_i(\mathbf d),X_j(\mathbf d)]]=2a_{ji}d_{ij}X_{i}(\mathbf d)
\end{align}
yields
\begin{align}
	(2\alpha_i(h)+\alpha_j(h))a_{ji}d_{ij}X_i(\mathbf d)=\alpha_i(h)a_{ji}d_{ij}X_i(\mathbf d).
\end{align}
So $\varsigma_{ij}(h)=\alpha_i(h)+\alpha_j(h)=0$, and $h\in\mathfrak{t}_{S(\mathbf d)}$. Moreover, (\ref{eq:hact}) and (\ref{eq:hvact}) give $[v,X_i(\mathbf d)]=0$
for all $i\in I$. 
Suppose $v\neq 0$, and let $v[k]$ be its nonzero component of highest root height $k<0$. By (\ref{eq:4.2}), the component of root height $k+1$ in $[v,X_i(\mathbf d)]$ is $[v[k],e_i]$. Hence $[v[k],e_i]=0$ for all $i\in I$. Since $\mathfrak g$ is finite-dimensional simple Lie algebra, $v[k]$ must be a nonzero multiple of the positive root vector in $\mathfrak g$ of highest root, contradicting $k<0$. Thus $v=0$ and $\mathcal N_{\mathfrak g}(\mathfrak l_{\mathbf d})\cap\mathfrak b^-=\mathfrak t_{S(\mathbf d)}$.

Finally, applying (\ref{eq:dimld}) and (\ref{eq:dimtE}) we obtain
\begin{align}
	\dim \mathcal N_{\mathfrak g}(\mathfrak l_{\mathbf d})=\dim \mathfrak l_{\mathbf d}+\dim \mathfrak t_{S(\mathbf d)}=N+r-|S(\mathbf d)|.
\end{align}
\end{proof}

Let $\omega_j^{\vee}\in \mathfrak h$ ($j\in I$) be the fundamental coweight which is determined by $\alpha_i(\omega_j^{\vee})=\delta_{ij}$ for all $i,j\in I$.
Let
\begin{align}\label{eq;h*}
	h_{*}=\sum_{i\in B}\omega_i^{\vee}-\sum_{i\in W}\omega_i^{\vee}.
\end{align}
Then $\alpha_i(h_*)=1$ if $i\in B$ and
$\alpha_i(h_*)=-1$ if $i\in W$. Set
\begin{equation}\label{eq:m=l+h}
	\mathfrak m_{\mathbf d}
	=\mathfrak l_{\mathbf d}\rtimes\mathbb Ch_* .	
\end{equation}
For any $\overline{ij}\in E$, we have $\varsigma_{ij}(h_{*})=0$. By (\ref{eq:hact}),
$[h_*,X_i(\mathbf d)]=\alpha_i(h_*)X_i(\mathbf d)$ for all $i\in I$, so $[\mathfrak m_{\mathbf d},\mathfrak m_{\mathbf d}]$ contains every generator of $\mathfrak l_{\mathbf d}$ and contains $\mathfrak l_{\mathbf d}$. This gives
\begin{equation}\label{eq:[m,m]=l}
	[\mathfrak m_{\mathbf d},\mathfrak m_{\mathbf d}]
	=\mathfrak l_{\mathbf d}.
\end{equation}

\subsection{Model wonderful variety}

Before proving the main theorem of this section, we recall the definition and results on wonderful verieties and model homogeneous spaces in this subsection.
\begin{definition}\label{def:wdf}
	For a connected reductive algebraic group $G$ over $\mathbb C$,
	a \emph{wonderful variety $\mathcal W$ of rank $s$}  is an irreducible algebraic $G$-variety satisfying the following conditions.
	\begin{enumerate}
		\item $\mathcal W$ is smooth and complete.
		\item There is an open $G$-orbit $\mathcal W_{\mathrm{op}}$ whose complement has precisely $s$ irreducible components $\mathcal D_1,\cdots,\mathcal D_s$. Each $\mathcal D_i$ is a smooth $G$-stable prime divisor. The union $\bigcup_{i=1}^s\mathcal D_i$ has simple normal crossings, and the intersection $\bigcap_{i=1}^s\mathcal D_i$ is nonempty.
		\item Two points $x,y\in\mathcal W$ lie in the same $G$-orbit if and only if $\{i\mid x\in\mathcal D_i\}=\{i\mid y\in\mathcal D_i\}$.
	\end{enumerate}
\end{definition}
These $\mathcal D_i$'s are called \emph{boundary divisors} of $\mathcal W$.
For each subset $J\subseteq\{1,\cdots,s\}$, the corresponding orbit and its closure are
\begin{align}\label{eq:orbs}
	\mathbb{O}_J=(\bigcap_{j\in J}\mathcal D_j ) \setminus ( \bigcup_{i\notin J}\mathcal D_i ) ,\qquad \overline{\mathbb O}_J=\bigcap_{j\in J}\mathcal D_j,
\end{align}
here the intersection over empty set is understood to be $\mathcal W$, and the union over the empty set is empty. In particular, $\mathcal W$ has $2^s$ orbits, and $\bigcap_{i=1}^s\mathcal D_i$ is the unique closed orbit. 

Let $z$ be the unique $B^-$-fixed point of the closed orbit $\bigcap_{i=1}^s\mathcal D_i$. The \emph{spherical roots} of $\mathcal W$ are $T$-weights in the normal space $T_z\mathcal W /T_z(\bigcap_{i=1}^s\mathcal D_i)$ (e.g. \cite[Section 2.1]{BC2010}), we denote the set of all spherical roots by $\Sigma_{\mathcal W}$. Set $P_{\mathcal W}=\{g\in G\mid g\cdot z=z\}$, which is is a parabolic subgroup containing $B^-$. The parabolic subgroup opposite to $P_{\mathcal W}$ with respect to $T$ stabilizes the open $B^{+}$-orbit in $\mathcal W$ (e.g. \cite[Section 1.1.2]{BL2011}). Let $S^P_{\mathcal W}\subset\Pi$ be the set of simple roots of the standard Levi subgroup of $P_{\mathcal W}$. 
Under the assumption
\begin{align}\label{eq:nonsimple}
	\Pi\cap\Sigma_{\mathcal W}=\emptyset,
\end{align}
the \emph{spherical system} of $\mathcal W$ is determined by the pair $(S^P_{\mathcal W},\Sigma_{\mathcal W})$ (e.g. \cite[Section 3.2]{BC2010}). For the axiomatic definition of a spherical system for semisimple algebraic group, see \cite[Definition 3.1 and Definition 3.2]{BC2010}.
\begin{remark}
	In general the spherical system of a wonderful $G$-variety $\mathcal W$ without the assumption (\ref{eq:nonsimple}) is a triple $(S^P_{\mathcal W},\Sigma_{\mathcal W},\mathcal A_{\mathcal W})$. A color is a $B^{+}$-stable prime divisor of the open $G$-orbit. A simple root $\alpha$ moves a color if the minimal parabolic subgroup associated with $\alpha$ and containing $B^{+}$ does note stabilize that divisor. The set $\mathcal A_{\mathcal W}$ consists of the colors moved by at least one root in $\Pi\cap\Sigma_{\mathcal W}$, and equips with the restricted Cartan pairing $\mathbb Z\mathcal A_{\mathcal W}\times \mathbb Z\Sigma_{\mathcal W}\longrightarrow \mathbb Z$. Thus (\ref{eq:nonsimple}) implies $\mathcal A_{\mathcal W}=\emptyset$. See \cite[Appendix A.2.1-A.2.2]{Luna2007} and \cite[Section 1.2.1]{BL2011}.
\end{remark}

A \emph{spherical subalgebra} of $\mathfrak g$ is a subalgebra $\mathfrak g'$ such that there exists a Borel subalgebra $\mathfrak b'\subset\mathfrak g$ satisfying $\mathfrak b'+\mathfrak g'=\mathfrak g$. For instance, the subalgebra $\mathfrak l_{\mathbf d}$ and $\mathfrak m_{\mathbf d}$ are both spherical subalgebra since $\mathfrak l_{\mathbf d}+\mathfrak b^-=\mathfrak m_{\mathbf d}+\mathfrak b^-=\mathfrak g$.

Recall that a homogeneous space $G/K$ with a closed algebraic subgroup $K$ of $G$ is called \emph{quasi-affine} if it is isomorphic to an open subvariety of an affine variety. Such a quasi-affine space is called \emph{model} if its algebra of regular functions $\mathbb C[G/K]$ has the decomposition
\begin{align}\label{eq:decom}
	\mathbb C[G/K]\cong\bigoplus_{\lambda\in\Lambda^+(G)}V(\lambda)
\end{align}
as $G$-modules. Here $\Lambda^+(G)$ denotes the set of all dominant integral weights of $G$, and $V(\lambda)$ is the finite-dimensional irreducible $G$-module of highest weight $\lambda$.

The main result of Luna's work \cite{Luna2007} states that there exists a wonderful $G$-variety,
whose $G$-orbits parametrize the $G$-equivariant isomorphism classes of model homogeneous spaces as follows. For a connected semisimple algebraic group $G$, let $\mathcal M_{G}$ be Luna's model wonderful variety. If $K\subseteq G$ is a fixed closed subgroup for which $G/K$ is model, then there exits a unique point $x\in\mathcal M_G$ with stabilizer $\operatorname{Stab}_G(x)=\mathcal N_G(K)$, so the corresponding orbit is $G\cdot x\cong G/\mathcal N_G(K)$. Thus the $G$-orbits of $\mathcal M_G$ parametrize the $G$-equivariant isomorphism classes of model homogeneous spaces. Conversely, for every $x\in\mathcal M_G$, the homogeneous space $G/(\operatorname{Stab}_G(x))^{\sharp}$ is model with $\mathcal N_G((\operatorname{Stab}_G(x))^{\sharp})=\operatorname{Stab}_G(x)$, where $(\operatorname{Stab}_G(x))^{\sharp}$ is the intersection of the kernels of all algebraic group homomorphisms $\operatorname{Stab}_G(x)\longrightarrow\mathbb C^{\times}$.

In Luna's notations, $R_{\mathrm{mod}}$ is the set of the sums of two distinct adjacent simple roots, and $S_{\mathrm{pair}}(G)=\emptyset$ for our simply connected $G$ \cite[Section 3.1]{Luna2007}. Thus we have the following description in our notations.
\begin{proposition}\cite[Section 3.1]{Luna2007}\label{def:luna}
	The spherical system of the model wonderful variety $\mathcal M_G$ is $S^P_{\mathcal M_G}=\emptyset$ and $\Sigma_{\mathcal M_G}=\{\varsigma_{iw}\mid\overline{iw}\in E\}$.
\end{proposition}

For the purpose of proving the main theorem of this section, we also introduce the following two useful facts.
\begin{proposition}\cite[Theorem 1.1 and the preceding discussion therein]{L2009}\label{thm:losev}
	Let $\mathfrak g'\subseteq\mathfrak g$ be a spherical Lie algebra satisfying $\mathcal{N}_{\mathfrak g}(\mathfrak g')=\mathfrak g'$. The $G$-orbit closure $\overline{G\cdot\mathfrak g'}\subseteq\operatorname{Gr}_{\dim \mathfrak g'}(\mathfrak g)$ is smooth. Moreover, it is the unique wonderful variety where the open $G$-orbit $G\cdot\mathfrak g'$ is embedded into.
\end{proposition}
\begin{proposition}\cite[Theorem 5.1]{BC2010}\label{thm:bravi1}
	Let $G$ be a semisimple group of adjoint type. To any spherical system $(S^p,\Sigma)$ for $G$, where the set of spherical roots $\Sigma$ contains no simple root, there corresponds a (unique up to $G$-isomorphism) wonderful $G$-variety.
\end{proposition}

\subsection{The two Grassmannian orbit closures}

Write $\mathbf 1\in\mathbb A^{E}$ for the edge parameter with all coordinates one. Since $S(\mathbf 1)=E$, (\ref{eq:dimtE}) gives $\dim \mathfrak t_{E}=1$. By (\ref{eq;h*}), $h_*$ is a nonzero element of $\mathfrak t_E$, so 
Lemma \ref{lem:nor} gives  $\mathcal N_{\mathfrak g}(\mathfrak l_{\mathbf 1})=\mathfrak m_{\mathbf 1}$. The Jacobi identity and (\ref{eq:[m,m]=l}) imply  $\mathcal N_{\mathfrak g}(\mathfrak m_{\mathbf 1})\subset \mathcal N_{\mathfrak g}(\mathfrak l_{\mathbf 1})$, it follows that
\begin{align}\label{eq:selfnor}
	\mathcal N_{\mathfrak g}(\mathfrak m_{\mathbf 1})=\mathfrak m_{\mathbf 1}.
\end{align}
Take reduced orbit closures
\begin{align}
	\mathcal X=\overline{G\cdot\mathfrak m_{\mathbf 1}}
	\subseteq\operatorname{Gr}_{N+1}(\mathfrak g),
	\qquad
	\mathcal Y=\overline{G\cdot\mathfrak l_{\mathbf 1}}
	\subseteq\operatorname{Gr}_N(\mathfrak g).
\end{align}
When $r=1$, $\mathbb A^E$ consists of a single point and these
notations retain their evident meaning. 

By (\ref{eq:isophin}), $h_{*}\notin\mathfrak l_{\mathbf d}$ for every $\mathbf d$. On the opens set of $L\in\operatorname{Gr}_N(\mathfrak g)$ with $h_*\notin L$, the map $L\mapsto L+\mathbb Ch_*$ is regular. Composing the map $Q$ in Proposition \ref{prop:regular} induces a regular morphism 
\begin{align}\label{eq:F}
	\mathbb{A}^{E}\longrightarrow\operatorname{Gr}_{N+1}(\mathfrak g)\quad\text{by}\quad \mathbf d\longmapsto \mathfrak m_{\mathbf d}.
\end{align}
By Lemma \ref{lem:Torb}, the image of edge parameters with support being the whole set $E$ is a $T$-orbit since $\mathbb Ch_{*}$ is preserved by $T$. Because it is dense and $\mathcal X$ is close, the image of (\ref{eq:F}) is contained $\mathcal X$. Equivalently, we obtain a regular morphism
\begin{align}\label{eq:FF}
	F:\mathbb{A}^{E}\longrightarrow\mathcal X\quad\text{by}\quad \mathbf d\longmapsto \mathfrak m_{\mathbf d}.
\end{align} 
\begin{lemma}\label{lem:Xwdf}
	The variety $\mathcal X$ is a wonderful variety with $r-1$ irreducible boundary divisors.
\end{lemma}
\begin{proof}
	Since $\mathfrak m_{\mathbf 1}$ is spherical and $\mathcal N_{\mathfrak g}(\mathfrak m_{\mathbf 1})=\mathfrak m_{\mathbf 1}$, Proposition \ref{thm:losev} shows that $\mathcal X$ is a wonderful variety. By (\ref{eq:stabW}) and (\ref{eq:selfnor}), the Lie algebra of  $\operatorname{Stab}_G(\mathfrak m_{\mathbf 1})$ is $\mathfrak m_{\mathbf 1}$, hence the tangent space of the $G$-orbit $G\cdot\mathfrak m_{\mathbf 1}$ at $\mathfrak m_{\mathbf 1}$ is
	\begin{align}
		T_{\mathfrak m_{\mathbf 1}}(G\cdot\mathfrak m_{\mathbf 1})\cong \mathfrak g/\mathfrak m_{\mathbf 1}.
	\end{align}
	Hence 
	\begin{align}\label{eq:dimX}
		\dim\mathcal X=\dim G\cdot\mathfrak m_{\mathbf 1}=\dim G-\dim \mathfrak m_{\mathbf 1}=N+r-1.
	\end{align}

	By definition, $\mathfrak l_{\mathbf 0}=\mathfrak n^+$ and $\mathfrak m_{\mathbf 0}=\mathfrak n^+\oplus\mathbb Ch_{*}$. It is easy to see that the Borel subgroup $B^+$ preserves $\mathfrak n^+$, and that the torus $T$ preserves $\mathbb Ch_{*}$. Moreover, $\operatorname{Ad}(u)h_{*}-h_{*}\in \mathfrak n^+$ for $u\in U^+$. It follows that $B^+=TU^+$ preserves $\mathfrak m_{\mathbf 0}$. Conversely, if $g\in G$ fixes $\mathfrak m_{\mathbf 0}$, then it also fixes the derived algebra $\mathfrak n^{+}$. Since $\operatorname{Stab}_G(\mathfrak n^{+})=B^{+}$, this forces $g\in B^+$, so $\operatorname{Stab}_{G}(\mathfrak m_{\mathbf 0})=B^+$. Hence we derive
	\begin{align}
		G\cdot\mathfrak m_{\mathbf 0}\cong G/\operatorname{Stab}_G(\mathfrak m_{\mathbf 0})=G/B^+.
	\end{align}
	The flag variety $G/B^{+}$ is a projective variety, hence $G\cdot\mathfrak m_{\mathbf 0}$ is closed in $\operatorname{Gr}_{N+1}(\mathfrak g)$. Since $\mathfrak m_{\mathbf 0}=F(\mathbf 0)\in\mathcal X$ by (\ref{eq:FF}), $G\cdot\mathfrak m_{\mathbf 0}$ is the closed orbit in $\mathcal {X}$. It dimension is given by
	\begin{align}\label{eq:dimob0}
		\dim G\cdot\mathfrak m_{\mathbf 0}=\dim G-\dim B^{+}=N.
	\end{align} 
	Eqs. (\ref{eq:dimX}) and (\ref{eq:dimob0}) show that the codimension of $G\cdot\mathfrak m_{\mathbf 0}$ in $\mathcal X$ is
	\begin{align}\label{eq:codim}
		\operatorname{codim} G\cdot\mathfrak m_{\mathbf 0}=r-1.
	\end{align}
	Therefore, the wonderful variety $\mathcal X$ has exactly $r-1$ irreducible boundary divisors.
\end{proof}

\begin{theorem}\label{thm:wonderfulX}
	The wonderful variety $\mathcal X$ is $G$-equivariantly isomorphic to $\mathcal M_G$. The spherical roots are $\{\alpha_i+\alpha_j\mid\overline{ij}\in E\}$, and the closed orbit is isomorphic to the flag variety $G/B^+$.
\end{theorem}
\begin{proof}
	Recall the regular morphism $F:\mathbb A^{E}\longrightarrow \mathcal X$ in (\ref{eq:FF}).
	Firstly, we investigate the normal space $T_{\mathfrak m_0}\mathcal X/T_{\mathfrak m_0}(G\cdot\mathfrak m_{\mathbf 0})$ to the closed orbit $G\cdot\mathfrak m_{\mathbf 0}$ in $\mathcal X$ at $\mathfrak m_{\mathbf 0}$, which has dimension $r-1$ by (\ref{eq:codim}). For edge $\overline{iw}\in E$ with $i\in B$ and $w\in W$, let $s\mapsto\mathbf d_{iw}(s)$ be the one-parameter curve in $\mathbb A^{E}$, where $d_{iw}(s)=s$ and the other coordinates are all zero. The curve $s\mapsto F(\mathbf d_{iw}(s))$ passes through $\mathfrak m_{\mathbf 0}$ as $s=0$. Denote it tangent vector by
	\begin{align}\label{eq:eta}
		\eta_{iw}=\left.\frac{d}{ds}\right|_{s=0}F(\mathbf d_{iw}(s))=dF_{\mathbf 0}\left( \frac{\partial}{\partial d_{iw}}\right),
	\end{align}
	and let $[\eta_{iw}]$ be the image of $\eta_{iw}$ in the normal space.
	According to (\ref{eq:4.3}), we have
	\begin{align}\label{eq:tactscurve}
		t\cdot F(\mathbf d_{iw}(s))=F(\mathbf d_{iw}(\varsigma_{iw}(t)^{-1}s))\qquad (t\in T).
	\end{align}
	Differentiating (\ref{eq:tactscurve}) at $s=0$ we get
	\begin{align}\label{eq4.41}
		t\cdot\eta_{iw}=\varsigma_{iw}(t)^{-1}\eta_{iw}\qquad(t\in T),
	\end{align}
	hence $\eta_{iw}$ has weight $-\varsigma_{iw}$ under $T$.
	Under the canonical identification $T_{\mathfrak m_{\mathbf 0}}\operatorname{Gr}_{N+1}(\mathfrak g)=\operatorname{Hom}(\mathfrak m_{\mathbf 0},\mathfrak g/\mathfrak m_{\mathbf 0})$, differentiating the $X_i(\mathbf d_{iw}(s))$ and $X_w(\mathbf d_{iw}(s))$ gives
	\begin{align}\label{eq:etaneq0}
		\eta_{iw}(e_i)=0,\qquad \eta_{iw}(e_w)=-a_{wi}f_i\;\;(\operatorname{mod}\;\mathfrak m_{\mathbf 0})
	\end{align}
	by (\ref{eq:derivative}). In particular, $\eta_{iw}\neq 0$ since $a_{wi}\neq 0$ and $f_i\notin\mathfrak m_{\mathbf 0}$. By (\ref{eq4.41}), the weight of $\eta_{iw}$ is $-\varsigma_{iw}$.
	On the other hand, the subspace of weight $-\varsigma_{iw}$ in the tangent space $T_{\mathfrak m_{\mathbf 0}}(G\cdot\mathfrak m_{\mathbf 0})\cong\mathfrak g/\mathfrak b^+$ is one-dimensional. Indeed, it is spanned by the tangent vector induced by nonzero element $x\in\mathfrak g_{-\varsigma_{iw}}$, namely the map $y\mapsto [x,y]\;\mathrm{mod}\;\mathfrak m_{\mathbf 0}$. Since $[x,e_i]$ is a nonzero multiple of $f_w$ modulo $\mathfrak m_{\mathbf 0}$, it follows from (\ref{eq:etaneq0}) that $\eta_{iw}\neq 0$ modulo $T_{\mathfrak m_{\mathbf 0}}(G\cdot\mathfrak m_{\mathbf 0})$. Hence the class $[\eta_{iw}]$ in the normal space is nonzero, and it has distinct weight for distinct $\overline{iw}\in E$. Thus the set $\{[\eta_{iw}]\mid\overline{iw}\in E\}$ is linearly independent and has precisely $|E|$ elements, hence forms a basis of the normal space $T_{\mathfrak m_0}\mathcal X/T_{\mathfrak m_0}(G\cdot\mathfrak m_{\mathbf 0})$ by (\ref{eq:codim}).
	
	Next we compute the spherical system of $\mathcal X$. To transport the $B^{+}$-fixed point $\mathfrak m_0$ to a $B^-$-fixed point, let $w_l$ be the longest Weyl group element and choose a representative $\dot{w}_l\in \mathcal N_G(T)$. The point $z=\dot w_{l}\cdot\mathfrak m_{\mathbf 0}$ is fixed by $B^-$. The automorphism on $\mathcal X$ by $x\mapsto\dot w_l\cdot x$  preserves the closed orbit $G\cdot\mathfrak m_{\mathbf 0}$. It differential map not only sends $T_{\mathfrak m_{\mathbf 0}}\mathcal X$ to $T_{z}\mathcal X$, but also sends $T_{\mathfrak m_{\mathbf 0}}(G\cdot\mathfrak m_{\mathbf 0})$ to $T_{z}(G\cdot\mathfrak m_{\mathbf 0})$, hence induces a linear isomorphism on the normal spaces
	\begin{align}
		T_{\mathfrak m_{\mathbf 0}}\mathcal X/T_{\mathfrak m_{\mathbf 0}}(G\cdot\mathfrak m_{\mathbf 0})\overset{\sim}{\longrightarrow}T_{z}\mathcal X/T_{z}(G\cdot\mathfrak m_{\mathbf 0}).
	\end{align}
	It maps a vector of weight $\varsigma$ ot a vector of weight $w_l\varsigma$. Since $-w_l$ permutes the simple roots, the  spherical roots are $\Sigma_{\mathcal X}=\{-w_{l}\varsigma_{iw}\mid\overline{iw}\in E\}=\{\alpha_i+\alpha_w\mid\overline{iw}\in E\}$. The stabilizer of $z$ in $G$ is 
	\begin{align}
		\operatorname{Stab}_G(z)=\dot w_{l}\operatorname{Stab}_G(\mathfrak m_{\mathbf 0})\dot w_{l}^{-1}=\dot w_{l}B^+\dot w_{l}^{-1}=B^-.
	\end{align}
	The standard Levi subgroup of $B^-$ is $T$, so $S^P_{\mathcal X}=\emptyset$. 
	
	By Proposition \ref{def:luna}, the spherical system $(S^P_{\mathcal X},\Sigma_{\mathcal X})$ computed above precisely  coincides that of the model wonderful variety $\mathcal M_{G}$. Both actions of $G$ on $\mathcal X$ and $\mathcal M_{G}$ factor through $G_{\mathrm{ad}}$, and $\Sigma_{\mathcal X}$ contains no simple roots. Applying Proposition \ref{thm:bravi1} to $G_{\mathrm{ad}}$ yields a $G_{\mathrm{ad}}$-equivariant isomorphism $\mathcal X\cong\mathcal M_{G}$. This isomorphism is $G$-equivariant through the quotient map $G\twoheadrightarrow G_{\mathrm{ad}}$.	
\end{proof}

\begin{theorem}\label{thm:Xdivorb}
	The following statements hold for the model wonderful variety $\mathcal X$.
	\begin{enumerate}
		\item Its boundary divisors can be indexed by $\overline{iw}\in E$ so that the pullbacks $F*D_{iw}$ is the reduced divisors $\{d_{iw}=0\}$.
		\item Every $G$-orbit has nonempty intersection with $F(\mathbb A^{E})$.
		\item Two points $\mathfrak m_{\mathbf d}$ and $\mathfrak m_{\mathbf d'}$ lie in the same $G$-orbit if and only if $S(\mathbf d)=S(\mathbf d')$. Hence we call $S(\mathbf d)$ the support of the orbit $G\cdot\mathfrak m_{\mathbf d}$ in $E$.
		\item The orbit $G\cdot\mathfrak m_{\mathbf d}$ has dimension $N+|S(\mathbf d)|$, and its closure in $\mathcal X$ is the union of the orbits with supports contained in $S(\mathbf d)$.
	\end{enumerate}
\end{theorem}

\begin{proof}
	To show the assertions (i)-(iv), we study the boundary divisors in $\mathcal X$.
	Since the intersection of boundary divisors of $\mathcal X$ is the closed orbit $G\cdot\mathfrak m_{\mathbf 0}$, the normal space to $G\cdot\mathfrak m_{\mathbf 0}$ at $\mathfrak m_0$ is the direct sum of the one-dimensional normal space to each boundary divisor at $\mathfrak m_{\mathbf 0}$. Using the basis $\{[\eta_{iw}]\mid\overline{iw}\in E\}$ of $T_{\mathfrak m_{\mathbf 0}}\mathcal X/T_{\mathfrak m_{\mathbf 0}}(G\cdot\mathfrak m_{\mathbf 0})$ obtained in Theorem \ref{thm:wonderfulX}, we have $T$-equivariant isomorphism
	\begin{align}\label{eq:isonormal}
		T_{\mathfrak m_{\mathbf 0}}\mathcal X/T_{\mathfrak m_{\mathbf 0}}(G\cdot\mathfrak m_{\mathbf 0})\overset{\sim}{\longrightarrow} \bigoplus_{D}T_{\mathfrak m_{\mathbf 0}}\mathcal X/T_{\mathfrak m_{\mathbf 0}} D\quad\text{by}\quad [v]\longmapsto (v\text{ mod }T_{\mathfrak m_{\mathbf 0}}D)_D,
	\end{align}
	where the direct summing on the right hand side is over all boundary divisors $D$ of $\mathcal X$. 
	Moreover, each $T_{\mathfrak m_{\mathbf 0}}\mathcal X/T_{\mathfrak m_{\mathbf 0}} D$ is a one-dimensional $T$-weight space. Since the $T$-weights of $[\eta_{iw}]$'s are distinct with each other, there exists unique $D$ such that $[\eta_{iw}]\neq0$ ($\mathrm{mod}\;T_{\mathfrak m_{\mathbf 0}}D$), we denote it by $D_{iw}$. Equivalently, $\eta_{iw}\notin T_{\mathfrak m_{\mathbf 0}}D_{iw}$ and $\eta_{iw}\in T_{\mathfrak m_{\mathbf 0}}D$ for every other boundary divisor $D$.
	
	Since $\mathcal X$ is smooth, $D_{iw}$ is an effective Cartier divisor by Definition \ref{def:wdf} (ii). The dense open subset $(\mathbb C^{\times})^{E}\subset \mathbb A^{E}$ is a $T$-orbit by Lemma \ref{lem:Torb}, and is mapped into the open orbit $G\cdot\mathfrak m_{\mathbf 1}$ by $F$. Since $\mathbb A^{E}$ is integral and the image $F((\mathbb C^{\times})^{E})$ is disjoint from any $D_{iw}$, the pullback $F^*D_{iw}$ is a well-defined effective Cartier divisor with support
	\begin{align}\label{eq:supp}
		\operatorname{Supp}F^{*}D_{iw}\subseteq \bigcup_{\overline{jk}\in E}\{d_{jk}=0\},
	\end{align}
	here $\{d_{jk}=0\}$ denotes the hyperplane determined by $d_{jk}=0$. Every irreducible component of this support has codimension one, so it must coincide one of the hyperplane in the union (\ref{eq:supp}). Write $n_{jk}\in\mathbb N$ for the multiplicity of $\{d_{jk}=0\}$ in $F^{*}D_{iw}$. By unique factorization in the polynomial algebra $\mathbb C[\mathbb A^{E}]$, the ideal of the pullback $F^*D_{iw}$ is generated by
	\begin{align}\label{eq:p1}
		P_{iw}(\mathbf d)=c\prod_{\overline{jk}\in E}d_{jk}^{n_{jk}}\quad\text{with }c\in\mathbb C^\times,
	\end{align}
	Choose a local defining equation $p_{iw}$ for $D_{iw}$ at $\mathfrak m_{\mathbf 0}$. Both $p_{iw}\circ F$ and $P_{iw}$ generate the ideal of the pullback $F^*D_{iw}$ at $\mathbf 0$, so we have
	\begin{align}\label{eq:p2}
		p_{iw}\circ F=uP_{iw}
	\end{align}
	for a unit $u\in\mathcal O_{\mathbb A^{E},\mathbf 0}^{\times}$. 
	Restricting (\ref{eq:p2}) to the $iw$-th coordinate, the chain rule gives
	\begin{align}\label{eq:p3}
		\left.\frac{\partial p_{iw}\circ F}{\partial d_{iw}}\right|_{\mathbf d=\mathbf 0}=(d p_{iw})_{\mathfrak m_{\mathbf 0}}(dF_{\mathbf 0}(\frac{\partial}{\partial d_{iw}}))=(d p_{iw})_{\mathfrak m_{\mathbf 0}}(\eta_{iw})\neq 0.
	\end{align}
	Since $P_{iw}(\mathbf 0)=0$ and $u(\mathbf 0)\neq 0$, Eqs. (\ref{eq:p2}) and (\ref{eq:p3}) give
	\begin{align}\label{eq:p4}
		\left.\frac{\partial P_{iw}}{\partial d_{iw}}\right|_{\mathbf d=\mathbf 0}\neq 0.
	\end{align}
	For the monomial in (\ref{eq:p1}), the partial derivative along $d_{iw}$ is nonzero at $\mathbf 0$ only if $n_{iw}=1$ and $n_{jk}=0$ for any other edge $\overline{jk}$, this forces
	\begin{align}
		P_{iw}(\mathbf d)=cd_{iw}.
	\end{align}
	Consequently, we have
	\begin{align}\label{eq:4.52}
		F^*D_{iw}=\{d_{iw}=0\}
	\end{align}
	as an effective Cartier divisor on $\mathbb A^{E}$.
	In particular, $F(\mathbf d)\in D_{iw}$ if and only if $d_{iw}=0$. This proves assertion (i). 
	
	By (\ref{eq:orbs}), every orbit in $\mathcal X$ is given by
	\begin{align}\label{eq:orbss}
		\mathbb O_S=( \bigcap_{\overline{iw}\in E\setminus S}D_{iw}) \setminus( \bigcup_{\overline{jk}\in S}D_{jk})\quad\text{with }S\subseteq E.
	\end{align}
	By (\ref{eq:4.52}), $F(\mathbf d)\in\mathbb O_S$ if and only if $S(\mathbf d)=S$. This proves (ii) and (iii), and the subset $S$ is precisely the support of $\mathbb O_S$ defined in (iii). Using (\ref{eq:orbs}) again, we have
	\begin{align}
		\overline{\mathbb O}_S=\bigcap_{\overline{iw}\in E\setminus S}D_{iw}=\bigcup_{S'\subseteq S}\mathbb O_{S'}
	\end{align}
	Eq. (\ref{eq:orbss}) implies that
	the orbit $\mathbb O_S$ is open in the intersection boundary divisors indexed by $E\setminus S$. These divisors meet tansversely, os its codimension in $\mathcal X$ is $|E|-|S|$. Substituting (\ref{eq:dimX}) gives
	\begin{align}
		\dim \mathbb O_S=\dim \mathcal X-|E|+|S|=N+|S|.
	\end{align}
	The last assertion (iv) follows and proof is thus completed.
\end{proof}

By Theorem \ref{thm:Xdivorb} (ii),
for any $\mathfrak m\in\mathcal X$ there exists $g\in G$ and $\mathbf d\in\mathbb A^{E}$ such that $\mathfrak m=\operatorname{Ad}(g)\mathfrak m_{\mathbf d}$. By (\ref{eq:4.3}) and Lemma \ref{lem:Torb}, $Q$ sends $(\mathbb C^{\times})^{E}$ into $G\cdot\mathfrak l_{\mathbf 1}$. The continuity of $Q$ gives $Q(\mathbb A^{E})\subseteq \mathcal Y$, so (\ref{eq:[m,m]=l}) yields
\begin{align}\label{eq:bramm}
	[\mathfrak m,\mathfrak m]=[\operatorname{Ad}(g)\mathfrak m_{\mathbf d},\operatorname{Ad}(g)\mathfrak m_{\mathbf d}]=\operatorname{Ad}(g)[\mathfrak m_{\mathbf d},\mathfrak m_{\mathbf d}]=\operatorname{Ad}(g)\mathfrak l_{\mathbf d}\in \mathcal Y.
\end{align}
Consider the tautological bundle
\begin{align}
	\mathcal S=\{(\mathfrak m, x)\in\mathcal X\times \mathfrak g\mid x\in\mathfrak m\}
\end{align}
and the bundle morphism 
\begin{align}
	\pounds:\bigwedge\nolimits^2 \mathcal S\longrightarrow \mathcal X\times\mathfrak g\quad \text{by}\quad (\mathfrak m,x\wedge y)\longmapsto(\mathfrak{m},[x,y]).
\end{align}
By (\ref{eq:bramm}), the fiber of $\pounds$ at $\mathfrak m$ has image $[\mathfrak m,\mathfrak m]$ of dimension $N$. Since $\mathcal X$ is reduced, its image $\operatorname{Im}\pounds$ is a subbundle of rank $N$ of the trivial bundle $\mathcal X\times\mathfrak g$. The universal property of Grassmannian gives a regular morphism $\mathcal X\longrightarrow \operatorname{Gr}_N(\mathfrak g)$ by sending $\mathfrak m$ to $[\mathfrak m,\mathfrak m]$, which lies in $\mathcal Y$ by (\ref{eq:bramm}). Since $\mathcal X$ is reduced, the defining ideal of $\mathcal Y$ is pulled back to zero. This gives a regular morphism 
\begin{align}\label{eq:[m,m]=l-map}
	\pi:\mathcal X\longrightarrow\mathcal Y\quad\text{by}\quad
	\mathfrak m\longmapsto[\mathfrak m,\mathfrak m].
\end{align}
\begin{theorem}\label{thm:wonderY}
	The map $\pi$ is a $G$-equivariant isomorphism. Consequently, $\mathcal Y$ is $G$-equivariantly isomorphic to $\mathcal M_G$, and the assertions (i)-(iv) in Theorem \ref{thm:Xdivorb} for boundary divisors and orbits also hold for $\mathcal Y$.
\end{theorem}
\begin{proof}
	The adjoint action of $G$ preserves the Lie bracket, so $\pi$ is $G$-equivariant. The image $\pi(\mathcal X)$ is closed since $\mathcal X$ is a projective variety. Moreover, the dense orbit $G\cdot\mathfrak l_{\mathbf 1}=\pi(G\cdot\mathfrak m_{\mathbf 1})$ is contained in $\pi(\mathcal X)$, so $\pi(\mathcal X)=\mathcal Y$ and $\pi$ is surjective. It remains to prove that $\pi$ is an isomorphism.
	
	We first show that $\pi$ is finite. Fix $\mathbf d\in\mathbb A^{E}$ and write $S(\mathbf d)$ for its support. Theorem \ref{thm:Xdivorb} gives
	\begin{align}\label{eq:dimorbX}
		\dim G\cdot\mathfrak m_{\mathbf d}=N+|S(\mathbf d)|,
	\end{align}
	Lemma \ref{lem:nor} similarly gives
	\begin{align}\label{eq:dimorbY}
		\dim G\cdot\mathfrak l_{\mathbf d}=\dim G-\dim \mathcal N_{\mathfrak g}(\mathfrak l_{\mathbf d})=N+|S(\mathbf d)|.
	\end{align}
	By (\ref{eq:bramm}), $\pi$ maps $G\cdot\mathfrak m_{\mathbf d}$ equivariantly onto $G\cdot\mathfrak l_{\mathbf d}$. Hence the restriction $\pi|_{G\cdot\mathfrak m_{\mathbf d}}:G\cdot\mathfrak m_{\mathbf d}\longrightarrow G\cdot\mathfrak l_{\mathbf d}$ on the orbit is $G$-equivariantly surjective. This implies that the fiber $\pi|_{G\cdot\mathfrak m_{\mathbf d}}^{-1}(\operatorname{Ad}(g)\mathfrak l_{\mathbf d})$ for all $g\in G$ has dimension
	\begin{align}
		\dim G\cdot\mathfrak m_{\mathbf d}-\dim G\cdot\mathfrak l_{\mathbf d} =0.
	\end{align}
	Thus $\pi|_{G\cdot\mathfrak m_{\mathbf d}}^{-1}(\operatorname{Ad}(g)\mathfrak l_{\mathbf d})$ is finite. There are only finite many orbits in $\mathcal X$, so $\pi$ has finite fibers. Since $\mathcal X$ is projective and $\mathcal Y$ is separated, $\pi$ is proper and hence finite.
	
	By (\ref{eq:dimorbY}), the orbit $G\cdot\mathfrak l_{\mathbf 0}$ has dimension $N$, and every orbit in $\mathcal X$ mapped to $G\cdot\mathfrak l_{\mathbf 0}$ has empty support. By Theorem \ref{thm:Xdivorb}(iii), the only such orbit is $G\cdot\mathfrak m_{\mathbf 0}$. In addition, both $\mathfrak m_{\mathbf 0}$ and $\mathfrak l_{\mathbf 0}$ have stabilizer $B^{+}$, so  $G\cdot\mathfrak m_{\mathbf 0}\cong G/B^{+}\cong G\cdot\mathfrak l_{\mathbf 0}$ where the isomorphism is given by $\operatorname{Ad}(g)\mathfrak m_{\mathbf 0}\mapsto gB^{+}\mapsto \operatorname{Ad}(g)\mathfrak l_{\mathbf 0}$. It follows that $\pi^{-1}(\mathfrak l_{\mathbf 0})=\{\mathfrak m_{\mathbf 0}\}$. We also obtain the isomorphism of tangent spaces on the orbits
	\begin{align}\label{eq:tangentorb}
		d\pi_{\mathfrak m_{\mathbf 0}}:T_{\mathfrak m_{\mathbf 0}}(G\cdot\mathfrak m_{\mathbf 0})\overset{\sim}{\longrightarrow}T_{\mathfrak l_{\mathbf 0}}(G\cdot\mathfrak l_{\mathbf 0}).
	\end{align}
	
	We can show that $d\pi_{\mathfrak m_{\mathbf 0}}$ is injective on the whole tangent space $T_{\mathfrak m_{\mathbf 0}}\mathcal X$ as follows. By the proof in Theorem \ref{thm:wonderfulX}, the normal space $T_{\mathfrak m_{\mathbf 0}}\mathcal X/T_{\mathfrak m_{\mathbf 0}}(G\cdot\mathfrak m_{\mathbf 0})$ admits a basis $\{[\eta_{iw}]\mid\overline{iw}\in E\}$. Since $\pi\circ F=Q$, by (\ref{eq:eta}) we have
	\begin{align}\label{eq:dQ0}
		d\pi_{\mathfrak m_{\mathbf 0}}(\eta_{iw})=dQ_{\mathbf 0}\left( \frac{\partial}{\partial d_{iw}} \right)\qquad(\overline{iw}\in E).
	\end{align}
	Using the same arguments for $[\eta_{iw}]$'s as in Theorem \ref{thm:wonderfulX} we could verify that all quotient images $[d\pi_{\mathfrak m_{\mathbf 0}}(\eta_{iw})]$ of above tangent vectors in the normal space $T_{\mathfrak l_{\mathbf 0}}\mathcal Y/T_{\mathfrak l_{\mathbf 0}}(G\cdot\mathfrak l_{\mathbf 0})$ are linearly independent. Hence the induced map on the normal space
	\begin{align}
		\widetilde{d\pi_{\mathfrak m_{\mathbf 0}}}:T_{\mathfrak m_{\mathbf 0}}\mathcal X/T_{\mathfrak m_{\mathbf 0}}(G\cdot\mathfrak m_{\mathbf 0}){\longrightarrow}T_{\mathfrak l_{\mathbf 0}}\mathcal Y/T_{\mathfrak l_{\mathbf 0}}(G\cdot\mathfrak l_{\mathbf 0})\quad\text{by }[\eta_{iw}]\longmapsto [d\pi_{\mathfrak m_{\mathbf 0}}(\eta_{iw})]
	\end{align}
	is an injection.
	Together with (\ref{eq:tangentorb}), this proves the injectivity of $d\pi_{\mathfrak m_{\mathbf 0}}$. 
	
	Since $\pi$ is finite and the fiber $\pi^{-1}(\mathfrak l_{\mathbf 0})=\{\mathfrak m_{\mathbf 0}\}$, the coordinate ring $A$ of this fiber is a local Artinian $\mathbb C$-algebra with residue field $\mathbb C$. Let $\mathfrak a$ be its maximal ideal. A tangent vector at $\mathfrak m_{\mathbf 0}$ is tangent to the fiber precisely when its image under $d\pi_{\mathfrak m_{\mathbf 0}}$ is zero. Hence
	\begin{align}
		T_{\mathfrak m_{\mathbf 0}}(\pi^{-1}(\mathfrak l_{\mathbf 0}))=\ker d\pi_{\mathfrak m_{\mathbf 0}}=0.
	\end{align}
	This implies the cotangent space $\mathfrak a/\mathfrak a^2=0$. As $A$ is a finite-dimensional local $\mathbb C$-algebra, $\mathfrak a$ is finitely generated. Nakayama's lemma gives $\mathfrak a=0$. Hence $A=\mathbb C$ ,and the fiber $\pi^{-1}(\mathfrak l_{\mathbf 0})$ is a single reduced point.
	
	Finally, consider the pullback $\pi^{\sharp}:\mathcal O_{\mathcal Y}\longrightarrow\pi_{*}\mathcal O_{\mathcal X}$, where $\mathcal O_{\mathcal X}$ and $\mathcal O_{\mathcal Y}$ are the structure sheaves of regular functions on $\mathcal X$ and $\mathcal Y$ respectively.  If there exists an open subset $U\subseteq\mathcal Y$ and a function $f\in \mathcal O_{\mathcal Y}(U)$ such that $\pi^{\sharp}(f)=0$ on $\pi^{-1}(U)$, then surjectivity of $\pi$ implies $f$ vanishes at every closed point of $U$. Since $U$ is a reduced complex variety, $f=0$. Thus $\pi^{\sharp}$ is injective. Let $\mathfrak r$ be the maximal ideal of $\mathcal O_{\mathcal Y,\mathfrak l_{\mathbf 0}}$. Because $\pi$ is finite, the stalk $(\pi_{*}\mathcal O_{\mathcal X})_{\mathfrak l_{\mathbf 0}}$ is a finite $\mathcal O_{\mathcal Y,\mathfrak l_{\mathbf 0}}$-module, and 
	\begin{align}
		(\pi_{*}\mathcal O_{\mathcal X})_{\mathfrak l_{\mathbf 0}}/\mathfrak r (\pi_{*}\mathcal O_{\mathcal X})_{\mathfrak l_{\mathbf 0}}=A=\mathbb C.
	\end{align}
	The class of $1$ generates this quotient. According to Nakayama's lemma, $1$ generates $(\pi_{*}\mathcal O_{\mathcal X})_{\mathfrak l_{\mathbf 0}}$ as an $\mathcal O_{\mathcal Y,\mathfrak l_{\mathbf 0}}$-module. Thus, the morphism on stalks $\pi^{\sharp}_{\mathfrak l_{\mathbf 0}}:\mathcal O_{\mathcal Y,\mathfrak l_{\mathbf 0}}\longrightarrow(\pi_{*}\mathcal O_{\mathcal X})_{\mathfrak l_{\mathbf 0}}$ is surjective. Now set
	\begin{align}
		C=\{\mathfrak l\in\mathcal Y\mid \pi^{\sharp}_{\mathfrak l}:\mathcal O_{\mathcal Y,\mathfrak l}\longrightarrow(\pi_*\mathcal O_{\mathcal X})_{\mathfrak l}\text{ is not surjective}\}.
	\end{align}
	Then $C$ is precisely the set of points where the cokernel of $\pi^{\sharp}$ is nontrivial.
	It is $G$-stable since $\pi$ is $G$-equivariant, and is closed since the cokernel of $\pi^{\sharp}$ is a coherent sheaf. If $C$ were nonempty, then it inverse image $\pi^{-1}(C)$ would be a nonempty closed $G$-stable subset of $\mathcal X$. 
	The closure of every orbit in the wonderful variety $\mathcal X$ contains the unique closed orbit $G\cdot\mathfrak m_{\mathbf 0}$. This would give $\mathfrak m_{\mathbf 0}\in \pi^{-1}(C)$ and $\mathfrak l_{\mathbf 0}\in C$, a contradiction. It follows that $\pi^{\sharp}$ is surjective. Therefore, $\pi^{\sharp}$ is isomorphism of sheaves of algebras
	
	For every affine open subset $V\subseteq\mathcal Y$, the inverse image $\pi^{-1}(V)$ is affine since $\pi$ is finite. We now have the isomorphism $\mathcal O_{\mathcal Y}(V)\overset{\sim}{\longrightarrow}\mathcal O_{\mathcal X}(\pi^{-1}(V))$. So $\pi$ is an isomorphism over each $V$, and therefore is an isomorphism globally. This completes the proof.
\end{proof}

Recall the open chart $\Omega$ in (\ref{eq:openchart}).
For every subspace $L\subset\mathfrak g$ satisfying 
\begin{align}\label{eq:comb}
	L\oplus\mathfrak b^{-}=\mathfrak g,
\end{align}
the projection from $\mathfrak g=\mathfrak n^+\oplus\mathfrak b^-$ along $\mathfrak b^{-}$ to $\mathfrak n^{+}$ gives a linear isomorphism $L\cong \mathfrak n^{+}$. For each $x\in\mathfrak n^{+}$, the corresponding point in $L$ via this isomorphism can be written as $x+l(x)$ with $l(x)\in\mathfrak b^-$. We obtain a linear map $l:\mathfrak n^{+}\longrightarrow\mathfrak b^-$. Conversely, given a linear map $l\in\operatorname{Hom}_{\mathbb C}(\mathfrak n^{+},\mathfrak b^{-})$, the graph $\{x+l(x)\mid x\in\mathfrak n^+\}$ is a subspace of $\mathfrak g$ satisfying (\ref{eq:comb}). In fact, the open chart $\Omega$ is isomorphic to $\operatorname{Hom}_{\mathbb C}(\mathfrak n^{+},\mathfrak b^{-})$. 

Set $\mathcal Y^{\circ}=\mathcal Y\cap\Omega$. It is open in $\mathcal Y$ and closed in the affine chart $\Omega\cong\operatorname{Hom}_{\mathbb C}(\mathfrak n^{+},\mathfrak b^{-})$, so it is affine.
By Lemma \ref{lem:2.3}, each $\mathfrak l_{\mathbf d}$ belongs to $\mathcal Y^{\circ}$. Since $U^{-}$ preserves $\mathfrak b^{-}$, we have $\operatorname{Ad}(u)\mathfrak l_{\mathbf d}\in\mathcal Y^{\circ}$. Consequently, we have the morphism
\begin{align}
	\Theta:U^{-}\times\mathbb A^{E}\longrightarrow\mathcal Y^{\circ}\quad\text{by}\;\;(u,\mathbf d)\longmapsto \operatorname{Ad}(u)\mathfrak l_{\mathbf d}.
\end{align}
In particular, $\Theta(1,\mathbf 0)=\mathfrak l_{0}=\mathfrak n^{+}$.

\begin{proposition}\label{prop:affiso}
	The morphism $\Theta$ is an isomorphism.
\end{proposition}
\begin{proof}
	We first consider tangent map $d\Theta_{(1,\mathbf 0)}:T_{(1,\mathbf 0)}(U^-\times\mathbb A^{E})\longrightarrow T_{\mathfrak l_{\mathbf 0}}\mathcal Y^{\circ}$. Since $\mathcal Y^{\circ}$ open in $\mathcal Y$, we have $T_{\mathfrak l_{\mathbf 0}}\mathcal Y=T_{\mathfrak l_{\mathbf 0}}\mathcal Y^{\circ}$. In the direction along $U^{-}$, it is the differential of the map $\Theta(u,\mathbf 0)=\operatorname{Ad}(u)\mathfrak n^{+}$. because the stabilizer of $\mathfrak n^{+}$ is $B^+$, this differential identities $\mathfrak n^-$ with $T_{\mathfrak l_{0}}(G\cdot\mathfrak l_{\mathbf 0})\cong \mathfrak g/\mathfrak b^{+}$. In the direction along $\mathbb A^{E}$, $\Theta(1,\mathbf d)=\mathfrak l_{\mathbf d}=Q(\mathbf d)$, so the differential is $dQ_{\mathbf 0}$. By Theorem \ref{thm:wonderY} and (\ref{eq:dQ0}), the image $[dQ_{\mathbf 0}(\partial/\partial d_{iw})]$ ($\overline{iw}\in E$) in the normal space $T_{\mathfrak l_{\mathbf 0}}\mathcal Y/T_{\mathfrak l_{\mathbf 0}}(G\cdot\mathfrak l_{\mathbf 0})$ forms a basis. Combining these two directions, wit follows that $d\Theta_{(1,\mathbf 0)}$ is an isomorphism.
	
	Recall the cocharacter $\upsilon:\mathbb C^{\times}\longrightarrow T$ determined by $-\sum_{\gamma\in\Phi^{+}}\gamma^{\vee}=-2\rho^{\vee}$ in Step 1 of the proof of Theorem \ref{thm:3.2}. For $\mathfrak g$ of every finite type, $\left\langle \alpha_i,\upsilon \right\rangle=-2$. Therefore, $\upsilon(s)$ scales the coordinate in exponential coordinates on $U^{-}$ indexed by $\beta\in\Phi^{+}$ by $s^{-\left\langle \beta,\upsilon \right\rangle }$, and it scales each edge coordinated by $s^4$ according to (\ref{eq:4.3}), as shown in (\ref{eq:deg2}). 
	Thus the nonnegative grading (\ref{eq:grad2})-(\ref{eq:grad22}) on $\mathbb C[U^{-}\times\mathbb A^{E}]$ applies here as well, and the maximal ideal at $(1,\mathbf 0)$ is 
	\begin{align}
		\mathfrak a_{(1,\mathbf 0)}=\{f\in\mathbb C[U^{-}\times \mathbb A^{E}]\mid f(1,\mathbf 0)=0\}=\bigoplus_{m>0}\mathbb C[U^{-}\times\mathbb A^{E}]_m
	\end{align}
	as in (\ref{eq:maxideal}) and (\ref{eq:maxideal2}). 
	
	Choose $\{e_{\alpha}\in\mathfrak g_{\alpha}\mid \alpha\in\Phi^{+}\}$ as a basis of $\mathfrak n^{+}$, and $\{h_i\in\mathfrak h,\; f_{\alpha}\in\mathfrak g_{-\alpha}\mid i\in I,\; \alpha\in\Phi^{+}\}$ as a basis of $\mathfrak b^-$. Define $\iota_{\alpha,\beta},\;\iota_{\alpha,i}\in\operatorname{Hom}_{\mathbb C}(\mathfrak n^{+},\mathfrak b^{-})$ by
	\begin{align}
		\iota_{\alpha,\beta}(e_{\alpha'})=\delta_{\alpha,\alpha'}f_{\beta},\;\;\iota_{\alpha,i}(e_{\alpha'})=\delta_{\alpha,\alpha'}h_i.
	\end{align}
	Then $\{\iota_{\alpha,\beta},\;\iota_{\alpha,i}\mid\alpha,\beta\in\Phi^{+},i\in I\}$ forms a basis of $\operatorname{Hom}_{\mathbb C}(\mathfrak n^{+},\mathfrak b^{-})$. The dual basis $\{\iota^{*}_{\alpha,\beta},\;\iota^{*}_{\alpha,i}\mid\alpha,\beta\in\Phi^{+},i\in I\}$ consists of the coordinates functions which generate the coordinate ring $\mathbb C[\operatorname{Hom}_{\mathbb C}(\mathfrak n^{+},\mathfrak b^{-})]$ freely. 
	
	Define
	\begin{align}\label{eq:grading}
		\mathbb C[\mathcal Y^\circ]_m=\{f\in\mathbb C[\mathcal Y^{\circ}]\mid f(\operatorname{Ad}(\upsilon(s))\mathfrak l)=s^mf(\mathfrak l)\text{ for all }s\in\mathbb C^{\times},\;\mathfrak l\in\mathcal Y^{\circ}\}.
	\end{align}
	Identify $\mathfrak l\in\mathcal Y^{\circ}$ with the linear map $l\in\operatorname{Hom}_{\mathbb C}(\mathfrak n^{+},\mathfrak b^{-})$ such that
	\begin{align}
		\mathfrak l=\{x+l(x)\mid x\in\mathfrak n^{+}\}.
	\end{align}
	Since  $T$ preserves $\mathfrak n^{+}$ and $\mathfrak b^{-}$, we have
	\begin{align}
		\operatorname{Ad}(\upsilon(s))\mathfrak l=&\:\{\operatorname{Ad}(\upsilon(s))x+\operatorname{Ad}(\upsilon(s))l(x)\mid x\in\mathfrak n^{+}\}\nonumber\\
		=&\:\{y+\operatorname{Ad}(\upsilon(s))l\operatorname{Ad}(\upsilon(s))^{-1}(y)\mid y\in\mathfrak n^{+}\},
	\end{align}
	hence the corresponding linear map of $\operatorname{Ad}(\upsilon(s))\mathfrak l$ is $\operatorname{Ad}(\upsilon(s))\circ l\circ \operatorname{Ad}(\upsilon(s))^{-1}$.
	Note
	\begin{align}
		&\iota_{\alpha,\beta}^{*}(\operatorname{Ad}(\upsilon(s))\circ l\circ \operatorname{Ad}(\upsilon(s))^{-1})=s^{-\left\langle \beta,\upsilon\right\rangle-\left\langle \alpha,\upsilon\right\rangle }\iota_{\alpha,\beta}^{*}(l),\label{eq4.76}\\
		&\iota_{\alpha,i}^{*}(\operatorname{Ad}(\upsilon(s))\circ l\circ \operatorname{Ad}(\upsilon(s))^{-1})=s^{-\left\langle \alpha,\upsilon\right\rangle }\iota_{\alpha,i}^{*}(l).\label{eq4.77}
	\end{align}
	By (\ref{eq4.76}) and (\ref{eq4.77}), the restriction $\iota_{\alpha,\beta}^*|_{\mathcal Y^\circ}$ belongs to $\mathbb C[\mathcal Y^{\circ}]_{-\left\langle \beta,\upsilon\right\rangle-\left\langle \alpha,\upsilon\right\rangle}$ and the restriction  $\iota_{\alpha,i}^*|_{\mathcal Y^\circ}$ belongs to  $\mathbb C[\mathcal Y^{\circ}]_{-\left\langle \alpha,\upsilon\right\rangle}$ in the sense of (\ref{eq:grading}). These degrees are all positive because $\upsilon$ is strictly antidominant.  Since 
	$\mathbb C[\mathcal Y^{\circ}]$ is generated by these $\iota^{*}_{\alpha,\beta}|_{\mathcal Y^\circ},\;\iota^{*}_{\alpha,i}|_{\mathcal Y^\circ}$'s, Eq. (\ref{eq:grading}) gives a grading on $\mathbb C[\mathcal Y^{\circ}]$ with $\mathbb C[\mathcal Y^{\circ}]_0=\mathbb C$. Moreover, $\mathfrak l_{\mathbf 0}=\mathfrak n^{+}$ is the graph of the zero map, where all above generators of $\mathbb C[\mathcal Y^{\circ}]$ vanish. So the maximal ideal with respect to $\mathfrak l_{\mathbf 0}$ is
	\begin{align}
		\mathfrak a_{\mathfrak l_{\mathbf 0}}=\{f\in\mathbb C[\mathcal Y^\circ]\mid f(\mathfrak l_\mathbf 0)=0\}=\bigoplus_{m>0}\mathbb C[\mathcal Y^\circ]_m.
	\end{align}
	Finally, by (\ref{eq:4.3}) we have
	\begin{align}
		\Theta (t\cdot (u,\mathbf d))=&\:\Theta(tut^{-1},t\cdot\mathbf d)\nonumber\\
		=&\:\operatorname{Ad}(tut^{-1})\mathfrak l_{t\cdot\mathbf d}\nonumber\\
		=&\:\operatorname{Ad}(t)\operatorname{Ad}(u)\mathfrak l_{\mathbf d}\nonumber\\
		=&\:t\cdot \Theta(u,\mathbf d)
	\end{align}
	for all $t\in T$. Replacing $t$ with $\upsilon(s)$, we see that
	$\Theta^*:\mathbb C[\mathcal Y^{\circ}]\longrightarrow\mathbb C[U^-\times \mathbb A^{E}]$ preserves the grading defined above. Taking the dual of the isomorphism $d\Theta_{(1,\mathbf 0)}$ of tangent spaces yields the isomorphism of cotangent spaces
	\begin{align}
		\Theta^*:\mathfrak a_{\mathfrak l_{\mathbf 0}}/\mathfrak a_{\mathfrak l_{\mathbf 0}}^2\longrightarrow \mathfrak a_{(1,\mathbf 0)}/\mathfrak a_{(1,\mathbf 0)}^2.
	\end{align}
	Applying Lemma \ref{eq:gradglobal} to $\Theta^*$ shows that $\Theta$ is an isomorphism. This completes the proof.
\end{proof}
\begin{remark}
	Suppose that $\mathfrak g$ is of simply laced type. The map
	\begin{align}\label{eq4.81}
		\mathcal T\longrightarrow \mathcal Y^{\circ}\quad\text{by}\;\;(y_i)_{i\in I}\longmapsto \left\langle y_i\mid i\in I \right\rangle 
	\end{align}
	is $\Theta\circ\Psi^{-1}$, where $\left\langle y_i\mid i\in I \right\rangle $ is the Lie subalgebra of $\mathfrak g$ generated by $\{y_i\mid i\in I\}$. Theorem \ref{thm:3.2} and Proposition \ref{prop:affiso} show that (\ref{eq4.81}) is an isomorphism of affine varieties.
\end{remark}

\section{Invariant vectors in finite-dimensional irreducible modules}
\label{sec5}

Let $V(\lambda)$ be the irreducible finite-dimensional
$\mathfrak g$-module of dominant integral highest weight $\lambda$,
and let $v_\lambda^+\ne0$ be its highest weight vector.
For a Lie subalgebra $\mathfrak k\subseteq\mathfrak g$ we set
\begin{align}
	V(\lambda)^{\mathfrak k}=\{v\in V(\lambda)\mid xv=0\text{ for all }x\in\mathfrak k\}.
\end{align}
One immediately has $V(\lambda)^{\mathfrak n^{+}}=\mathbb Cv^{+}_{\lambda}$. We also regard $V(\lambda)$ as the corresponding rational $G$-module. For a subgroup $K\subset G$ we set
\begin{align}
	V(\lambda)^{K}=\{v\in V(\lambda)\mid gv=v\text{ for all }g\in K\}.
\end{align}

\begin{lemma}\label{lem:upper}
Suppose $Y_i=e_i+z_i$ with
$z_i\in\mathfrak b^-$ for $i\in I$. Set 
\begin{align}
	V_0=\{v\in V(\lambda)\mid Y_iv=0\text{ for all $i\in I$}\}.
\end{align}
Then $V_0$ is a subspace of $V(\lambda)$. Let $pr_{\lambda}:V(\lambda)\longrightarrow\mathbb Cv_{\lambda}^{+}$ be the projection along $\bigoplus_{\mu\neq\lambda}V(\lambda)_{\mu}$. Its restriction $pr_{\lambda}|_{V_0}$ to $V_0$ is injective.  In particular, $\dim V_0\leqslant 1$.

\end{lemma}

\begin{proof}
It is easy to see that $V_0$ is a subspace of $V(\lambda)$ since it is the common kernel of the linear actions of each $Y_i$'s.
Grade $V(\lambda)$ by the height of $\lambda-\mu$ as follows,
\begin{align}
	V(\lambda)[k]
	=\begin{cases}
		\bigoplus_{\operatorname{ht}(\lambda-\mu)=k}V(\lambda)_\mu,&k\geqslant0,\\
		0,&k<0.
	\end{cases}
\end{align}
Then
\begin{align}\label{eq:5.5}
	e_i\cdot V(\lambda)[k]\subseteq V(\lambda)[k-1],\quad z_i\cdot V(\lambda)[k]\subseteq \bigoplus_{l\geqslant k}V(\lambda)[l],
\end{align}
since $z\in\mathfrak b^{-}$.
Take nonzero $v\in V_0$. Let $k_0$ be the smallest integer such that the component $v[k_0]$ in $V(\lambda)[k_0]$ is nonzero. By (\ref{eq:5.5}), the component of $Y_iv$ in degree $k_0-1$ is $e_iv[k_0]$, so $e_iv[k_0]=0$ for every $i$. Thus $v[k_0]\in \mathbb Cv_{\lambda}^+$. This implies $k_0=0$. Hence $pr_{\lambda}(v)\neq0$. Since $v$ is arbitrary, it follows that $\ker pr_{\lambda}|_{V_0}=0$. This proves the injectivity. 

Assume that there exist two linearly independent $v_1,v_2\in V_0$. Then $pr_{\lambda}(v_1)=av_{\lambda}^{+}$ and $pr_{\lambda}(v_2)=bv_{\lambda}^{+}$ with $a,b\in\mathbb C^{\times}$. We deduce that $bv_1-av_2\neq 0$ and $pr_{\lambda}(bv_1-av_2)=0$, this is impossible since $pr_{\lambda}|_{V_0}$ is injective. Therefore, $\dim V_0\leqslant1$.
\end{proof}

\begin{theorem}\label{thm:onedim}
For every dominant integral weight $\lambda$ and every $\mathbf d\in\mathbb A^E$, we have
\begin{align}
	\dim V(\lambda)^{\mathfrak l_{\mathbf d}}=1.
\end{align}
\end{theorem}

\begin{proof}
Recall that the generators of $\mathfrak l_{\mathbf d}$ satisfy (\ref{eq:4.2}), so
Lemma \ref{lem:upper} immediately gives
\begin{align}\label{eq:dimleq1}
	\dim V(\lambda)^{\mathfrak l_{\mathbf d}}\leqslant 1. 
\end{align}

Let $K=\operatorname{Stab}_{G}(\mathfrak m_{\mathbf d})$ and $K^{\sharp}=\bigcap_{\chi}\ker\chi$, where the intersection $\bigcap_{\chi}$ ranges over all algebraic group homomorphism $\chi:K\longrightarrow\mathbb C^{\times}$. The algebraic Peter-Weyl theorem gives the isomorphism
\begin{align}\label{eq:PW}
	\bigoplus_{\lambda\in\Lambda^{+}(G)}V(\lambda)^{*}\otimes V(\lambda)\overset{\sim}{\longrightarrow} \mathbb C[G],
\end{align}
which is determined by
\begin{align}\label{eq:PW1}
	\phi\otimes v\longmapsto [c_{\phi,v}:g\mapsto \phi(g\cdot v)]\qquad(v\in V(\lambda),\;\;\phi\in V(\lambda)^*).
\end{align}
Note
\begin{align}\label{eq:kact}
	c_{\phi,v}(gk)=\phi (gk\cdot v)=c_{\phi,k\cdot v}(g)\quad(g\in G,k\in K^{\sharp}).
\end{align}
Fix $\lambda$ and a basis $\phi_{1},\cdots,\phi_{m}$ of $V(\lambda)^*$. each element of $V(\lambda)^{*}\otimes V(\lambda)$ can be written as $\sum_{i=1}^m\phi_i\otimes v_i$, whose image under (\ref{eq:PW}) is $\sum_{i=1}^mc_{\phi_i,v_i}$ by (\ref{eq:PW1}). Suppose that
\begin{align}\label{eq:5.11}
	\sum_{i=1}^mc_{\phi_i,v_i}(gk)=\sum_{i=1}^mc_{\phi_i,v_i}(g)\quad\text{for all}\;\;g\in G,\;k\in K^{\sharp}.
\end{align}
By (\ref{eq:kact}) and the isomorphism (\ref{eq:PW}), (\ref{eq:5.11}) is equivalent to
\begin{align}
	\sum_{i=1}^mc_{\phi_i,v_i-k\cdot v_i}=0\quad\text{for all}\;\;k\in K^{\sharp},
\end{align}
which is also equivalent to
\begin{align}
	\sum_{i=1}^m\phi_i\otimes(v_i-k\cdot v_i)=0\quad\text{for all}\;\;k\in K^{\sharp}.
\end{align}
Since $\phi_{1},\cdots,\phi_{m}$ are linearly independent, we have $v_i\in V(\lambda)^{K^{\sharp}}$ for each $i$ and
\begin{align}
	\sum_{i=1}^m\phi_i\otimes v_i\in V(\lambda)^{*}\otimes V(\lambda)^{K^{\sharp}}.
\end{align}
Above arguments yields an isomorphism 
\begin{align}\label{eq:iso1}
	\bigoplus_{\lambda\in\Lambda^{+}(G)}V(\lambda)^{*}\otimes V(\lambda)^{K^{\sharp}}\overset{\sim}{\longrightarrow}\mathbb C[G]^{K^\sharp}=\mathbb C[G/K^{\sharp}]
\end{align}
of left $G$-modules.
By Theorem \ref{thm:wonderfulX}, $\mathcal X$ is $G$-equivalent to  Luna's model wonderful variety. Applying Luna's Theorem \cite[p.293]{Luna2007} to the point corresponding to $\mathfrak m_{\mathbf d}$ with stabilizer $K$ shows that $G/K^{\sharp}$ is a model homogeneous space. Thus $G/K^{\sharp}$ is quasi-affine, and its ring of regular functions has the decomposition
\begin{align}\label{eq:iso2}
	\mathbb C[G/K^{\sharp}]\cong \bigoplus_{\lambda\in\Lambda^{+}(G)}V(\lambda),
\end{align}
(cf. (\ref{eq:decom}) and the surrounding discussion). Note that $V(\lambda)^*\cong V(-w_l\lambda)$ and $\lambda\mapsto -w_l\lambda$ permutes the dominant integral weights, here $w_l$ is the longest element in the Weyl group. Comparing (\ref{eq:iso1}) and (\ref{eq:iso2}) shows that
\begin{align}\label{eq:dim=1}
	\dim V(\lambda)^{K^{\sharp}}=1.
\end{align}
By definition,
$\operatorname{Lie}(K^{\sharp})=\bigcap_{\chi}\ker d\chi$, where each differential $d\chi:\operatorname{Lie}(K)\longrightarrow \operatorname{Lie}(\operatorname{\mathbb C^{\times}})=\mathbb C$ is Lie algebra homomorphism. Since $\mathbb C$ is an abelian Lie algebra, we have $d\chi ([x,y])=0$ for any $x,y\in\operatorname{Lie}(K)$. By the fact that $\mathfrak l_{\mathbf d}=[\mathfrak m_{\mathbf d},\mathfrak m_{\mathbf d}]$ and $\mathfrak m_{\mathbf d}\subseteq\mathcal N_{\mathfrak g}(\mathfrak m_{\mathbf d})=\operatorname{Lie}(K)$, we have $d\chi(\mathfrak l_{\mathbf d})=0$. Hence
\begin{eqnarray}\label{eq:5.17}
	\mathfrak l_{\mathbf d}\subseteq \operatorname{Lie}(K^{\sharp}).
\end{eqnarray}
Differentiating the action of $K^{\sharp}$ we obtain the action of $\operatorname{Lie}(K^{\sharp})$ and
\begin{align}
	V(\lambda)^{K^{\sharp}}\subseteq V(\lambda)^{\operatorname{Lie}(K^{\sharp})}\subseteq V(\lambda)^{\mathfrak l_{\mathbf d}}.
\end{align}
Eqs. (\ref{eq:dimleq1}) and (\ref{eq:dim=1}) force
\begin{align}\label{eq:dimlieK}
	\dim V(\lambda)^{\operatorname{Lie}(K^{\sharp})}=1.
\end{align}
Apply (\ref{eq:dimleq1}) again we deduce $\dim V(\lambda)^{\mathfrak l_{\mathbf d}}=1$.
\end{proof}

\begin{proposition}\label{prop:sub}
For $K=\operatorname{Stab}_G(\mathfrak m_{\mathbf d})$
one has
\begin{align}\label{eq:LieK}
	\operatorname{Lie}(K)=\mathfrak l_{\mathbf d}\rtimes\mathfrak t_{S(\mathbf d)},\quad\operatorname{Lie}(K^\sharp)=\mathfrak l_{\mathbf d}.
\end{align}
\end{proposition}
\begin{proof}
	We have $\operatorname{Lie}(K)=\mathcal N_{\mathfrak g}(\mathfrak m_{\mathbf d})$.
	The Jacobi identity and Lemma \ref{lem:nor} give $\mathcal N_{\mathfrak g}(\mathfrak m_{\mathbf d})\subseteq \mathcal N_{\mathfrak g}(\mathfrak l_{\mathbf d})=\mathfrak l_{\mathbf d}\rtimes\mathfrak t_{S(\mathbf d)}$. Conversely, 
	$\mathfrak l_{\mathbf d}\subseteq\mathfrak m_{\mathbf d}$ and $\mathfrak t_{S(\mathbf d)}$ commutes with $h_{*}$, so $\mathcal N_{\mathfrak g}(\mathfrak m_{\mathbf d})=\mathfrak l_{\mathbf d}\rtimes\mathfrak t_{S(\mathbf d)}$. This proves the first identity in (\ref{eq:LieK}).
	
	The proof of Theorem \ref{thm:onedim} gives $\mathfrak l_{\mathbf d}\subseteq\operatorname{Lie}(K^{\sharp})$ (cf. (\ref{eq:5.17})). Since $K$ stabilizes $\mathfrak m_{\mathbf d}$, it also stabilizes its derived algebra $\mathfrak l_{\mathbf d}$. For any $\lambda\in\Lambda^{+}(G)$, $k\in K$, $x\in\mathfrak l_{\mathbf d}$ and $v\in V(\lambda)^{\mathfrak l_{\mathbf d}}$, we have
	\begin{align}
		x(kv)=k(\operatorname{Ad}(k^{-1})x)v=0.
	\end{align}
	Hence $kv\in V(\lambda)^{\mathfrak l_{\mathbf d}}$, and we obtain a $K$-module structure on the one-dimensional subspace $V(\lambda)^{\mathfrak l_{\mathbf d}}$. Equivalently, there exists an algebraic group homomorphism $\chi_{\lambda}:K\longrightarrow\mathbb C^{\times}$ such that $kv=\chi_{\lambda}(k)v$. Any element of $\operatorname{Lie}(K^\sharp)$ can be written as $x+h$ with $x\in\mathfrak l_{\mathbf d}$ and $h\in\mathfrak t_{S(\mathbf d)}$ according to the first equality in (\ref{eq:LieK}), then $h\in \operatorname{Lie}(K^\sharp)$ since $x\in \operatorname{Lie}(K^\sharp)$. So
	\begin{align}\label{eq:hactv}
		hv=d{\chi_\lambda}(h)v=0.
	\end{align}
	Choose nonzero $v\in V(\lambda)^{\mathfrak l_{\mathbf d}}$ by Theorem \ref{thm:onedim}. By Lemma \ref{lem:upper}, $v$ has a nonzero projection on $\mathbb Cv^{+}_{\lambda}$, which we denote by $v[\lambda]$. Because $h\in\mathfrak h$, we have $hv[\lambda]=\lambda(h)v[\lambda]$. Now (\ref{eq:hactv})
	forces $\lambda(h)=0$. But $\lambda$ can be arbitrary dominant integral weight, and all dominant integral weights span $\mathfrak h^{*}$, we have $h=0$. Consequently, $\operatorname{Lie}(K^\sharp)=\mathfrak l_{\mathbf d}$.
\end{proof}

\begin{theorem}\label{thm:poly}
There exists a unique polynomial map
\begin{align}
	p_\lambda:\mathbb A^E\longrightarrow V(\lambda)
\end{align}
such that $p_{\lambda}(\mathbf d)\in V(\lambda)^{\mathfrak l_{\mathbf d}}$, and the projection of $p_{\lambda}(\mathbf d)$ to $\mathbb Cv_{\lambda}^+$ is precisely $v_{\lambda}^+$. 

Moreover, for a weight $\mu\in\mathfrak h^*$, the component of $p_{\lambda}(\mathbf d)$ with weight $\mu$ is
\begin{equation}
  (p_\lambda(\mathbf d))_\mu=
    \begin{cases}
      (\prod\limits_{\overline{ij}\in E}d_{ij}^{m_{ij}})p_\lambda(\mathbf 1)_\mu,&\text{if }\lambda-\mu=\sum\limits_{\overline{ij}\in E}m_{ij}\varsigma_{ij}\text{ with }                     m_{ij}\in\mathbb N,\\
      0,&\text{if no such expression exists for }\lambda-\mu.
    \end{cases}\label{eq:edmono}
\end{equation}
The exponent vector in the first case is unique.
\end{theorem}
\begin{proof}
	For each $\mathbf d\in\mathbb A^{E}$, Theorem \ref{thm:onedim} gives $\dim V(\lambda)^{\mathfrak l_{\mathbf d}}=1$.
	By Lemma \ref{lem:upper}, there exists a unique vector $p_{\lambda}(\mathbf d)$ in $V(\lambda)^{\mathfrak l_{\mathbf d}}$ such that its projection $pr_{\lambda}(p_{\lambda}(\mathbf d))=v_{\lambda}^{+}$. For the first assertion, it remains to show that $p_{\lambda}$  polynomially dependent on $\mathbf d$. We consider the linear map
	\begin{align}
		L_\mathbf d:V(\lambda)\longrightarrow\bigoplus_{i\in I}V(\lambda)\quad\text{given by}\;\;v\longmapsto (X_i(\mathbf d)v)_{i\in I}.
	\end{align}
	Note
	\begin{align}\label{eq:dkl}
		\dim\ker L_\mathbf{d}=\dim V(\lambda)^{\mathfrak l_{\mathbf d}}=1.
	\end{align}
	We also denote by $L_{\mathbf d}$ its matrix under a fixed basis of $V(\lambda)$ and a fixed basis of $\bigoplus_{i\in I}V(\lambda)$ without confusion. The entries of $L_{\mathbf d}$ are polynomials in $\mathbf d$. Eq. (\ref{eq:dkl}) gives $\operatorname{rank}L_{\mathbf d}=\dim V(\lambda)-1$ for every $\mathbf d$. Let $W=\bigoplus_{\mu\neq\lambda}V(\lambda)_{\mu}$, then $V(\lambda)=\mathbb Cv_{\lambda}^+\oplus W$. Under this decomposition, we may write $p_{\lambda}(\mathbf d)=v_{\lambda}^{+}+w(\mathbf d)$ with $w(\mathbf d)\in W$. 
	
	Determining $p_{\lambda}(\mathbf d)$ is equivalent to solve the following linear equation
	\begin{align}\label{eq:lineareqs}
		L_{\mathbf d}|_W(w)=-L_{\mathbf d}(v_{\lambda}^{+})
	\end{align}
	for $w\in W$. If $W=0$, the equation (\ref{eq:lineareqs}) is trivial. Otherwise, fix $\mathbf d_0\in\mathbb A^{E}$. 
	By Lemma \ref{lem:upper}, $\ker L_{\mathbf d_0}\cap W=0$, so $L_{\mathbf d_0}|_W$ is injective and has rank $\dim W$. The columns of $L_{\mathbf d_0}|_W$ are therefore linearly independent. We may select basis such that the first $\dim W$ rows of $L_{\mathbf d_{0}}|_W$ are linearly independent. The corresponding $\dim W\times\dim W$ minor is nonzero at $\mathbf d_{0}$. Since the minor is a polynomial in $\mathbf d$, it is also nonzero on an open neighborhood $U_0$ of $\mathbf d_0$. Applying Cramer's rule to solve the first $\dim W$ linear equations of (\ref{eq:lineareqs}), we obtain the solution $w(\mathbf d)$ which is a regular function on $U_0$. We can solve $w(\mathbf d)$ on some open neighborhood of every point $\mathbf d_0$ by the existence of the invariant vector, and these solutions agree on the overlaps by uniqueness. Now we get a regular function $p_{\lambda}(\mathbf d)=v_{\lambda}^{+}+w(\mathbf d)$, it must be polynomial in $\mathbf d$ since it is defined on the affine space $\mathbb A^{E}$. This proves theorem's first assertion.
	
	Let $t\in T$. Eq (\ref{eq:4.3}) gives $t\cdot p_{\lambda}(\mathbf d)\in V(\lambda)^{\mathfrak l_{t\cdot\mathbf d}}$. Its highest weight component is $\lambda(t)v_{\lambda}^{+}$. The uniqueness of $p_{\lambda}$ yields
	\begin{align}
		p_{\lambda}(t\cdot \mathbf d)=\lambda(t)^{-1}t\cdot p_{\lambda}(\mathbf d).
	\end{align}
	This gives
	\begin{align}
		(p_{\lambda}(t\cdot \mathbf d))_{\mu}=\lambda(t)^{-1}\mu(t)(p_{\lambda}(\mathbf d))_{\mu},
	\end{align}
	hence every coordinate function $\psi$ of $(p_{\lambda}(\mathbf d))_{\mu}$ satisfies $\psi(t\cdot \mathbf d)=\lambda(t)^{-1}\mu(t)\psi(\mathbf d)$, so has $T$-weight $\mu-\lambda$.
	For a monomial $m(\mathbf d)=\prod_{\overline{ij}\in E}d_{ij}^{m_{ij}}$, we have
	\begin{align}
		m(t\cdot\mathbf d)=\prod_{\overline{ij}\in E}\varsigma_{ij}(t)^{-m_{ij}}m(\mathbf d)
	\end{align}
	by (\ref{eq:4.3}).
	Hence $m(\mathbf d)$ has $T$-weight $-\sum_{\overline{ij}\in E}m_{ij}\varsigma_{ij}$. Comparing coefficients of this monomial for all $t\in T$ show that $m(\mathbf d)$ occurs in the coordinate polynomial function $(p_{\lambda}(t\cdot \mathbf d))_{\mu}$ only if 
	\begin{align}\label{eq:lambda-mu}
		\lambda-\mu=\sum_{\overline{ij}\in E}m_{ij}\varsigma_{ij}. 
	\end{align}
	If the (\ref{eq:lambda-mu}) does not hold for any nonnegative integers $m_{ij}$'s, then $(p_{\lambda}(\mathbf d))_{\mu}=0$. Otherwise, the array $m_{ij}$'s is unique since $\varsigma_{ij}$'s are linearly independent. In this case, there exists $v_{\mu}\in V(\lambda)_{\mu}$ such that
	\begin{align}
		(p_{\lambda}(\mathbf d))_{\mu}=m(\mathbf d)v_{\mu}.
	\end{align}
	Taking $\mathbf d=\mathbf 1$, we have $v_{\mu}=p_{\lambda}(\mathbf 1)_{\mu}$. Now the theorem's second assertion follows.
\end{proof}

\section*{Acknowledgments}
This work is supported by the China Postdoctoral Science Foundation [2026M793371 and GZC20261681].

\section*{Declaration of generative AI and AI-assisted technologies}
The author used GPT-6.2 Astra to assist with exploring proof arguments, organizing formulas and to obtain feedback through a simulated pre-submission review of the manuscript. The author reviewed and revised all the AI-assisted content and takes full responsibility for the accuracy, integrity, and entire content of this article.


\begin{thebibliography}{99}

\bibitem{BGG2025}
A. Berenstein, A. Gainutdinov, and V. Gorbounov,
\emph{Generalized electrical Lie algebras},
Adv. Math. \textbf{478} (2025), Paper No. 110405.


\bibitem{BC2010}
P. Bravi and S. Cupit-Foutou,
\emph{Classification of strict wonderful varieties},
Ann. Inst. Fourier (Grenoble) \textbf{60} (2010), no. 2, 641--681.


\bibitem{BGM2016}
P. Bravi, J. Gandini, and A. Maffei,
\emph{Projective normality of model varieties and related results},
Represent. Theory \textbf{20} (2016), 39--93.


\bibitem{BL2011}
P. Bravi and D. Luna,
\emph{An introduction to wonderful varieties with many examples of type $F_4$},
J. Algebra \textbf{329} (2011), no. 1, 4--51.


\bibitem{BK2014}
N. Bushek and S. Kumar,
\emph{Hitchin's conjecture for simply-laced Lie algebras implies that for any simple Lie algebra},
Differential Geom. Appl. \textbf{35} (2014), 210--223.


\bibitem{CY2022} 
Y. Cai and H. Yan, 
\emph{Electrical Lie algebras, the Schrödinger algebras and their representations}, 
J. Geom. Phys. \textbf{181} (2022), Paper No. 104646.


\bibitem{Di2008}
J. Draisma and J. in 't panhuis,
\emph{Constructing simply laced Lie algebras from extremal elements},
Algebra Number Theory \textbf{2} (2008), no. 5, 551--572.


\bibitem{GCJ2021} 
D. Gao, Y. Cai and J. Jiang, 
\emph{Structure and representations for the electrical Lie algebra of type $D_4$}, 
J. Lie Theory, \textbf{31} (2021), no. 4, 1031--1044.


\bibitem{L2018} 
T. Lam, 
\emph{Electroid varieties and a compactification of the 
space of electrical networks}, 
Adv. Math. \textbf{338} (2018), 549--600.


\bibitem{LP2015}
T. Lam and P. Pylyavskyy,
\emph{Electrical networks and Lie theory},
Algebra Number Theory \textbf{9} (2015), no. 6, 1401--1418.


\bibitem{L2009}
I. V. Losev,
\emph{Demazure embeddings are smooth},
Int. Math. Res. Not. IMRN (2009), no. 14, 2588--2596.


\bibitem{Luna2007}
D. Luna,
\emph{La vari\'et\'e magnifique mod\`ele},
J. Algebra \textbf{313} (2007), no. 1, 292--319.


\bibitem{NS2025} 
J. Nehme and C. Stroppel,
\emph{The quantum $\varepsilon$lectrical Hopf algebra and categorification of Fock space},
preprint (2025). arXiv:2504.17952.


\bibitem{Su2014}
Y. Su,
\emph{Electrical Lie algebra of classical types},
preprint (2014). arXiv:1410.1188.

\end{thebibliography}
\end{document}